\documentclass[11pt]{article}
\usepackage[a4paper,margin=26mm]{geometry}
\usepackage{amsmath,amssymb,amsthm}
\ifdefined\pdfglyphtounicode
  \InputIfFileExists{glyphtounicode-cmex.tex}{}{}
\fi
\usepackage[hidelinks]{hyperref}
\numberwithin{equation}{section}
\newtheorem{lem}{Lemma}[section]
\newtheorem{prop}[lem]{Proposition}
\newtheorem{thm}[lem]{Theorem}
\newtheorem{cor}[lem]{Corollary}
\title{Existence of minimizers for critical $\mathrm{SU}(N+1)$ Toda systems
with sign-changing prescribed functions\thanks{L.~Sun acknowledges
support from the National Natural Science Foundation of China
(Grant No.~12571055), partial support from the 111 Project
(No.~D23017), and support from the Program for Science and Technology
Innovative Research Team in Higher Educational Institutions of
Hunan Province, China.}}
\author{Linlin Sun$^{1}$ and Xiaobao Zhu$^{2}$\\[0.6em]
{\small $^{1}$School of Mathematics and Computational Science, Xiangtan University, Xiangtan 411105, China}\\
{\small \href{mailto:sunll@xtu.edu.cn}{\nolinkurl{sunll@xtu.edu.cn}}}\\[0.4em]
{\small $^{2}$School of Mathematics, Renmin University of China, Beijing 100872, China}\\
{\small \href{mailto:zhuxiaobao@ruc.edu.cn}{\nolinkurl{zhuxiaobao@ruc.edu.cn}} (corresponding author)}}
\hypersetup{
  pdftitle={Existence of minimizers for critical SU(N+1) Toda systems with sign-changing prescribed functions},
  pdfauthor={Linlin Sun and Xiaobao Zhu}
}
\date{}
\begin{document}
\maketitle
\begin{abstract}
We consider the $\mathrm{SU}(N+1)$ Toda functional on a closed
Riemann surface of area one. For every fixed $N\geq2$ we allow
any number of the parameters $0<\rho_i\leq4\pi$ to be critical
and all the smooth prescribed functions $h_i$ to change sign,
provided each is positive somewhere.
By comparing the minimum values with the energy of one admissible
function, we confine the possible concentration points of the
$i$th component to a compact subset of $\{h_i>0\}$.
We prove that the functional has a smooth minimizer if
\[
 \Delta_g\log h_i+8\pi-\rho_{i-1}-\rho_{i+1}-2K>0
\]
on this subset for each $i$ with $\rho_i=4\pi$, where $K$ is the
Gaussian curvature and $\rho_0=\rho_{N+1}=0$.
Requiring this inequality on all of $\{h_i>0\}$ would exclude
a change of sign of $h_i$. We give examples in every genus
at least two in which all the $h_i$ change sign.
To obtain a necessary inequality at each concentration point,
we vary the scales in the comparison functions independently,
even when several nonadjacent components concentrate at the same point.
\end{abstract}

\section{Introduction}\label{ex-intro}
The critical Toda system presents two difficulties when the prescribed
functions change sign. A concentration point of $e^{u_i}$ at a zero of
$h_i$ would leave no atom in the measure $h_i e^{u_i}\,dv_g$.
Even after we exclude such points, a condition on $\Delta_g\log h_i$
throughout $\{h_i>0\}$ can be too restrictive. In fact, if $h_i$
changes sign, then $\Delta_g\log h_i$ is unbounded below on this set.

We show that a single comparison of energies determines compact
subsets of the positive sets on which it suffices to test the
geometric inequalities. The comparison gives a bound on the
product of the values of the weights at all the concentration
points. To obtain a separate inequality at each point, we compute
the concentration level and vary one scale at a time.

\subsection{The system and its variational formulation}

Let $(M,g)$ be a closed connected Riemann surface of area one with
Gaussian curvature $K$, and take $\Delta_g=\operatorname{div}_g\nabla_g$.
Fix $N\geq2$. Let $A=(a_{ij})$ be the Cartan matrix of type $A_N$,
with $a_{ii}=2$, $a_{ij}=-1$ if $|i-j|=1$, and all other entries zero.
Write $A^{-1}=(a^{ij})$ and $j\sim i$ if $|j-i|=1$.
Given $\rho\in(0,4\pi]^N$ and $h_i\in C^\infty(M)$ with
$h_{i,\max}=\max_M h_i>0$, we consider the normalized
$\mathrm{SU}(N+1)$ Toda system
\begin{equation}\label{ex-system}
 \begin{cases}
 -\Delta_g u_i=\displaystyle\sum_{j=1}^N a_{ij}\rho_j(h_j e^{u_j}-1),\\[3pt]
 \displaystyle\int_M h_i e^{u_i}\,dv_g=1,
 \end{cases}
 \qquad 1\leq i\leq N.
\end{equation}
We call $i$ critical if $\rho_i=4\pi$. Put
$\bar w=\int_M w\,dv_g$ and $M_i^+=\{x\in M:h_i(x)>0\}$.
A vector $v\in H^1(M)^N$ is admissible if
$\int_Mh_i e^{v_i}\,dv_g>0$ for every $i$. On this domain set
\begin{align}\label{ex-functional}
 E(v)&=\frac12\sum_{i,j=1}^N a^{ij}
               \int_M\nabla v_i\cdot\nabla v_j\,dv_g,\notag\\
 J_\rho(v)&=E(v)+\sum_{i=1}^N\rho_i
       \left(\bar v_i-\log\int_Mh_ie^{v_i}\,dv_g\right).
\end{align}
Adding constants to the components leaves $J_\rho$ unchanged.
Subtracting $\log\int_M h_i e^{v_i}\,dv_g$ from each $v_i$ therefore
reduces minimization to the constraint
\begin{equation}\label{ex-constraint}
 \mathcal H=\left\{v\in H^1(M)^N:
  \int_M h_i e^{v_i}\,dv_g=1\ \text{for }1\leq i\leq N\right\}.
\end{equation}
The Euler--Lagrange equations on $\mathcal H$ are \eqref{ex-system}.

\subsection{A localized existence criterion}

Fix a constant $C_{\mathrm{MT}}=C_{\mathrm{MT},N}\geq0$ in the
sharp Moser--Trudinger inequality of Jost and Wang
\cite[Theorem~1.3]{JW2001},
\begin{equation}\label{ex-system-MT}
 4\pi\sum_{i=1}^N\left(\log\int_M e^{w_i}\,dv_g-\bar w_i\right)
 \leq E(w)+C_{\mathrm{MT}},\qquad w\in H^1(M)^N .
\end{equation}
This is their inequality with all parameters equal to $4\pi$ and
argument $A^{-1}w$. Only unweighted exponentials occur here.
For another proof, see Battaglia \cite[Theorem~1.3]{Battaglia2016}
with unit weights and no singular sources.
For any smooth admissible $v$ define
\begin{equation}\label{feas-sets}
 \begin{aligned}
 \vartheta_\rho(v)&=
  \exp\left\{-\frac{C_{\mathrm{MT}}+J_\rho(v)+
                   \sum_i\rho_i\log h_{i,\max}}{4\pi}\right\},\\
 \mathcal K_i(v)&=\{x\in M:h_i(x)\geq\vartheta_\rho(v)h_{i,\max}\}.
 \end{aligned}
\end{equation}
By \eqref{ex-system-MT}, Jensen's inequality and $\rho_i\le4\pi$,
\[
 -4\pi\log\vartheta_\rho(v)\geq
 \sum_i\rho_i\log
 \frac{h_{i,\max}\int_Me^{v_i}\,dv_g}{\int_M h_i e^{v_i}\,dv_g}\geq0 .
\]
Thus $0<\vartheta_\rho(v)\leq1$ and each $\mathcal K_i(v)$ is a
nonempty compact subset of $M_i^+$. For fixed $C_{\mathrm{MT}}$,
a comparison function with a smaller value of $J_\rho$ gives
smaller sets, in the sense of inclusion. Any valid upper bound
for the additive constant in \eqref{ex-system-MT} suffices.
Increasing this bound enlarges the sets $\mathcal K_i(v)$.

Set $\rho_0=\rho_{N+1}=0$. On $M_i^+$ define
\begin{equation}\label{ex-geometric-coefficients}
 \mathcal D_i(x;\rho)=\Delta_g\log h_i(x)+8\pi
                        -\rho_{i-1}-\rho_{i+1}-2K(x).
\end{equation}
For $0<\epsilon<4\pi$ we use the approximation
\begin{equation}\label{ex-approximation}
 \rho_i^\epsilon=
 \begin{cases}
  4\pi-\epsilon,&\rho_i=4\pi,\\
  \rho_i,&\rho_i<4\pi .
 \end{cases}
\end{equation}

\begin{thm}[Concentration alternative and existence]\label{ex-existence}
Let $N$, $\rho$ and the $h_i$ be as above. For any sequence
$\epsilon\downarrow0$, let $u^\epsilon$ minimize $J_{\rho^\epsilon}$
on $\mathcal H$. After passage to a subsequence, exactly one of the
following alternatives holds.
\begin{enumerate}
\item[(i)] The sequence converges in $C^\infty(M)^N$ to a smooth
solution of \eqref{ex-system} minimizing $J_\rho$ on $\mathcal H$.
\item[(ii)] The set $I=\{i:\overline{u_i^\epsilon}\to-\infty\}$ is
nonempty and consists of critical indices. For each $i\in I$
there is a point $p_i\in M_i^+$ such that
\[
 e^{u_i^\epsilon}\,dv_g\rightharpoonup
 h_i(p_i)^{-1}\delta_{p_i},\qquad
 \mathcal D_i(p_i;\rho)\leq0 .
\]
Adjacent indices in $I$ have distinct concentration points.
For every smooth admissible $v$,
\[
 \prod_{i\in I}\frac{h_i(p_i)}{h_{i,\max}}\geq\vartheta_\rho(v),
 \qquad p_i\in\mathcal K_i(v)\quad(i\in I).
\]
\end{enumerate}
In particular, if there is a smooth admissible $v$ such that
\begin{equation}\label{ex-positivity}
 \mathcal D_i(x;\rho)>0\qquad\text{for all }x\in\mathcal K_i(v)
                     \text{ whenever }\rho_i=4\pi ,
\end{equation}
then only the first alternative can occur and $J_\rho$ attains
its infimum on $\mathcal H$.
\end{thm}

\begin{cor}\label{ex-parameter-cases}
For $N=3$, each row of Table~\ref{tab:three} gives sufficient
conditions for the compactness alternative in
Theorem~\ref{ex-existence}. In each row the sets are defined
using the same smooth admissible $v$, and parameters not fixed
at $4\pi$ lie in $(0,4\pi)$.
\end{cor}
\begin{table}[htbp]
\centering
\caption{Sufficient conditions for compactness when $N=3$.}\label{tab:three}
\small
\begin{tabular}{@{}ll@{}}
\hline
Parameters & Sufficient conditions\\[3pt]
\hline
$(4\pi,\rho_2,\rho_3)$
 & $\Delta_g\log h_1+8\pi-\rho_2-2K>0$ on $\mathcal K_1(v)$\\[3pt]
$(\rho_1,4\pi,\rho_3)$
 & $\Delta_g\log h_2+8\pi-\rho_1-\rho_3-2K>0$ on $\mathcal K_2(v)$\\[3pt]
$(4\pi,4\pi,\rho_3)$
 & $\Delta_g\log h_1+4\pi-2K>0$ on $\mathcal K_1(v)$\\
 & $\Delta_g\log h_2+4\pi-\rho_3-2K>0$ on $\mathcal K_2(v)$\\[3pt]
$(4\pi,\rho_2,4\pi)$
 & $\Delta_g\log h_i+8\pi-\rho_2-2K>0$ on $\mathcal K_i(v)$, $i=1,3$\\[3pt]
$(4\pi,4\pi,4\pi)$
 & $\Delta_g\log h_i+4\pi-2K>0$ on $\mathcal K_i(v)$, $i=1,3$\\
 & $\Delta_g\log h_2-2K>0$ on $\mathcal K_2(v)$\\
\hline
\end{tabular}
\end{table}
Substitution in \eqref{ex-geometric-coefficients} gives Table~\ref{tab:three}.
Interchanging $1$ and $3$ gives the two remaining cases.

For $N=2$, Li and Li \cite[Main Theorem]{LL2005} proved existence
of a minimizer when $\rho_1=\rho_2=4\pi$, $h_1=h_2=1$ and
$\max_M K<2\pi$. For two positive weights, Jost, Lin and Wang
\cite[Theorems~1.1 and~5.2]{JLW2006} proved that the infimum is attained under
$\mathcal D_i>0$ on $M$ for each critical $i$.
For singular two-component systems, see Fei \cite{Fei2025} for a
critical parameter and sign-changing weights, and Fei and Zhang
\cite{FZ2026} for several critical parameters.

In \cite[Theorem~1.3]{SZ2025I} we considered $\rho_1=4\pi$ and
$0<\rho_2<4\pi$. We imposed $\mathcal D_1(p;\rho)>0$ at a
maximum point of $2\log h_1+A_1$ on $M_1^+$, where $A_1$ is the
constant term for the first component of the limiting system.
When both parameters are critical, the hypotheses in
\cite[Theorem~1.4]{SZ2025II} include
\[
 \Delta_g\log h_i+4\pi-2K>0\quad\text{on }M_i^+,\qquad i=1,2.
\]
For general $N$ with one critical parameter $\rho_i$, Luo, the
first author and Wang \cite[Theorem~1.3]{LSW2026} constructed
initial data for which the Toda flow converges smoothly to a
solution. For constant background terms $Q_j=\rho_j$ their
geometric condition reads $\mathcal D_i>0$ on $M_i^+$.

The sets $\mathcal K_i(v)$ depend only on the given data, the
constant in \eqref{ex-system-MT} and the choice of $v$.
In particular, their definition requires no solution of a
limiting system. The following observation explains why the
domain of the geometric inequality matters even for a weight
with a degenerate zero set.

\begin{prop}[An obstruction on the full positive set]\label{feas-obstruction}
Let $h\in C^\infty(M)$ with $h_{\max}:=\max_Mh>0$, and let
$f\in C(M)$. If
\[
 \Delta_g\log h+f>0\qquad\hbox{on }\{h>0\},
\]
then $h\ge0$ on $M$, its zero set has measure zero, and
$\int_M f\,dv_g>0$.
\end{prop}
\begin{proof}
There exists $C>0$ such that $\Delta_g\log h\ge-C$ on $\{h>0\}$.
Let $t\downarrow0$ through regular positive values and set
$w_t=\log\max\{h,t\}$. In the sense of distributions, we have
\[
 (\Delta_gw_t)\,dv_g
 =\mathbf1_{\{h>t\}}\Delta_g\log h\,dv_g
   +\frac{|\nabla_gh|}{t}\,dS_g\big|_{\{h=t\}}\ge-C\,dv_g.
\]
Here $dS_g$ denotes length measure. The boundary term has a
positive sign because the outward normal to $\{h>t\}$ points
towards decreasing values of $h$.
It follows that $\mu_t=(\Delta_gw_t+C)\,dv_g$ is a nonnegative
measure and $\mu_t(M)=C$. Let $\mathcal G(x,y)$ be the symmetric
mean-zero Green function satisfying
\[
 -\Delta_{g,x}\mathcal G(x,y)=\delta_y-1,\qquad
 \int_M\mathcal G(x,y)\,dv_g(x)=0.
\]
Since $\mathcal G$ is bounded below, Green's formula gives
\[
 w_t(x)-\bar w_t=-\int_M\mathcal G(x,y)\,d\mu_t(y)\leq C'
\]
uniformly in $t$. Taking $x$ at a maximum of $h$, we obtain
\[
 |\{h\leq0\}|_g\log\frac{h_{\max}}t
 \leq\log h_{\max}-\bar w_t\leq C'.
\]
Thus $|\{h\leq0\}|_g=0$ and $h\geq0$ by continuity. Also,
\[
 \int_{\{h>t\}}(\Delta_g\log h+f)\,dv_g
 =\int_{\{h>t\}}f\,dv_g-\frac1t\int_{\{h=t\}}|\nabla_gh|\,dS_g .
\]
Letting $t\downarrow0$ and using monotone convergence on the
left, we get $0<\int_{\{h>0\}}(\Delta_g\log h+f)\,dv_g
\leq\int_M f\,dv_g$.
\end{proof}

In particular, if $h_i$ changes sign, then
$\inf_{M_i^+}\Delta_g\log h_i=-\infty$. Indeed, any finite lower
bound would allow us to apply Proposition~\ref{feas-obstruction}
with a sufficiently large constant $f$. This explains why we
restrict the geometric test to $\mathcal K_i(v)$.

Multiplying any $h_i$ by a positive constant does not change
$\vartheta_\rho(v)$ or the sets $\mathcal K_i(v)$. If $h_i$ has
a zero, then
\[
 \operatorname{dist}_g(\mathcal K_i(v),\{h_i=0\})
 \geq\frac{\vartheta_\rho(v)h_{i,\max}}
               {\|\nabla h_i\|_{L^\infty(M)}}.
\]
If $\int_Mh_i\,dv_g>0$ for all $i$, we can take $v=0$ and obtain
\begin{equation}\label{feas-zero-competitor}
 \vartheta_\rho(0)
 =e^{-C_{\mathrm{MT}}/(4\pi)}
  \prod_{i=1}^N
   \left(\frac{\int_Mh_i\,dv_g}{h_{i,\max}}\right)^{\rho_i/(4\pi)}.
\end{equation}
Each ratio on the right is at most one. If we decrease any parameter,
$\mathcal K_i(0)$ cannot grow and $\mathcal D_i$ cannot decrease.
Thus for $v=0$ it suffices to verify
\eqref{ex-positivity} when all the parameters equal $4\pi$.

If $\rho_i=4\pi$ for every $i$, condition \eqref{ex-positivity}
reduces to
\[
 \begin{cases}
 \Delta_g\log h_i+4\pi-2K>0 &\text{on }\mathcal K_i(v),\quad i=1,N,\\
 \Delta_g\log h_i-2K>0 &\text{on }\mathcal K_i(v),\quad 1<i<N .
 \end{cases}
\]
For $N=2$ only the first line occurs.

Suppose $M$ has genus $\gamma\geq2$. Fix $z\in M$ and let $f$ be the
mean-zero solution of $\Delta_g f=2(K-\bar K)$, where
$\bar K=4\pi(1-\gamma)$ by the Gauss--Bonnet formula.
Choose $c>0$ so that
\[
 a=c\exp(f-4\pi\mathcal G(\,\cdot\,,z)),\qquad \max_Ma=1 .
\]
In isothermal coordinates at $z$, the function
$4\pi\mathcal G(x,z)+2\log|x|$ is smooth. Thus $a$ extends
smoothly across $z$, $a(z)=0$, and on $M\setminus\{z\}$,
\[
 \Delta_g\log a-2K=-2\bar K-4\pi=4\pi(2\gamma-3)>0.
\]
For fixed $N$ take $h_i=a-\delta$ for all $i$, where
$0<\delta<\bar a/2$. At $\rho=4\pi\mathbf 1$ we have
\[
 \vartheta_{4\pi\mathbf1}(0)
 =e^{-C_{\mathrm{MT},N}/(4\pi)}
   \left(\frac{\bar a-\delta}{1-\delta}\right)^N
 \ge e^{-C_{\mathrm{MT},N}/(4\pi)}(\bar a/2)^N=:c_N>0.
\]
Hence $a\geq\delta+c_N(1-\delta)\geq c_N$ on every
$\mathcal K_i(0)$. Since $\log(a-\delta)\to\log a$ in
$C^2(\{a\geq c_N\})$, we obtain $\Delta_g\log h_i-2K>0$
there for all sufficiently small $\delta$. The functions $h_i$
are negative at $z$ and positive at any maximum of $a$. Thus the
same choice of sign-changing weights works for every
$\rho\in(0,4\pi]^N$ by \eqref{feas-zero-competitor}.

We follow the variational approach of Ding, Jost, Li and Wang
\cite{DJLW1997} to the critical scalar equation associated with
the curvature problem of Kazdan and Warner \cite{KW1974}.
For the system we use the potentials obtained by applying $A^{-1}$
to the components after subtracting their means.
In Section~\ref{sec-common-concentration} we use a maximum principle
for the indices with negative weights and a one-sided estimate
at the zeros. An orthogonal projection in the Dirichlet energy
then bounds the potentials corresponding to bounded means.
For minimizers, a variational square identity implies that adjacent
components cannot concentrate at the same point. We retain the local
Pohozaev identity for the independent statement about general solutions.

The first possible coincidence occurs for $A_3$, when the two
endpoints have a common pole. In Section~\ref{sec-comparison}
we group the indices with a common pole. The same projection
separates their contributions to the energy on a fixed disk,
where we apply Onofri's inequality to each component.
In Section~\ref{sec-tests} we
keep the smooth part of each Green function in the comparison
function. Its contribution to the Dirichlet integral cancels
a mean term exactly. We estimate the remaining interactions
uniformly in the ratios of the scales and prove
Theorem~\ref{ex-existence}.

\section{Localization and concentration of subcritical minimizers}\label{sec-common-concentration}

\subsection{Energy bounds and localization in arbitrary rank}\label{sec-uniform}

We begin with estimates valid for every fixed $N\geq2$.
The letter $C$ denotes constants independent of $\epsilon$.
Write $h^\pm=\max\{\pm h,0\}$. We use the scalar Moser--Trudinger
inequality on a closed surface in the form
\cite[Theorem~1.1]{DJLW1997}
\[
 \log\int_M e^{w-\bar w}\,dv_g\leq
 \frac1{16\pi}\int_M|\nabla w|^2\,dv_g+C,\qquad w\in H^1(M).
\]
Indeed, apply \eqref{ex-system-MT} to $A(w/2,0,\ldots,0)^T$
and keep only the first term on the left. The other terms are
nonnegative by Jensen's inequality and the energy equals
$\tfrac14\int_M|\nabla w|^2\,dv_g$. See also Moser \cite{Moser1971}
and Fontana \cite{Fontana1993} for the sharp exponential
inequalities.

The constraint is nonempty. Indeed, $h_i$ is bounded below by
a positive constant on some disk, while the contribution of
$\{h_i<0\}$ to $\int_M h_i e^{t h_i}\,dv_g$ is bounded in absolute
value for $t>0$. Hence $v_i=t h_i$ gives an admissible vector for
large $t$, which we normalize by constants.

For $w\in\mathcal H$, set $L_i(w)=\log\int_M e^{w_i}\,dv_g$ and
$L_i^0(w)=L_i(w)-\bar w_i$. The constraint gives
$L_i(w)\geq-\log h_{i,\max}$, and Jensen's inequality gives
$L_i^0(w)\geq0$. For $r\in(0,4\pi]^N$, substituting
$\bar w_i=L_i(w)-L_i^0(w)$ into $J_r$ and applying
\eqref{ex-system-MT} yields
\begin{equation}\label{ex-L1-argument}
 J_r(w)+C_{\mathrm{MT}}\geq
 \sum_{i=1}^N r_i L_i(w)+\sum_{i=1}^N(4\pi-r_i) L_i^0(w).
\end{equation}
In particular, $J_r$ is bounded below. Since $L_i^0(w)\geq0$,
we also have
\[
 J_r(w)\geq E(w)-(\max_i r_i)\sum_i L_i^0(w)-C .
\]
Using $4\pi\sum_i L_i^0(w)\leq E(w)+C_{\mathrm{MT}}$ once more gives
\begin{equation}\label{ex-subcritical-coercivity}
 J_r(w)\geq\left(1-\frac{\max_i r_i}{4\pi}\right)E(w)-C .
\end{equation}

For fixed $r\in(0,4\pi)^N$, \eqref{ex-L1-argument} bounds $L_i$
and $L_i^0$ along a minimizing sequence, hence also the means.
By \eqref{ex-subcritical-coercivity}, positive definiteness of
$A^{-1}$ and Poincar\'e's inequality, the sequence is bounded in
$H^1(M)^N$. After extraction it converges weakly in that space
and almost everywhere. Applying the scalar inequality to $q w_i$
bounds $e^{w_i}$ in $L^q(M)$ for each finite $q>1$. Uniform
integrability gives $L^1$ convergence of the exponentials, so the
limit belongs to $\mathcal H$. Weak lower semicontinuity of $E$
gives a minimizer. Every sufficiently small smooth variation
remains admissible and can be normalized by constants.
Taking the first variation of $J_r$ and multiplying by $A$ gives
\eqref{ex-system} with $r$ in place of $\rho$. Elliptic regularity
gives smoothness.

Let $\rho^\epsilon\in(0,4\pi)^N$ tend to $\rho\in(0,4\pi]^N$ and
let $u^\epsilon$ be any corresponding normalized minimizers. Thus
\begin{equation}\label{ex-approx-system}
 -\Delta_g u_i^\epsilon=\sum_{j=1}^N a_{ij}\rho_j^\epsilon
                 (h_je^{u_j^\epsilon}-1),\qquad
 \int_M h_i e^{u_i^\epsilon}\,dv_g=1,\qquad 1\leq i\leq N.
\end{equation}
Comparison with a fixed admissible vector bounds
$J_{\rho^\epsilon}(u^\epsilon)$ from above. Since the parameters
stay bounded away from zero, \eqref{ex-L1-argument} bounds each
$L_i(u^\epsilon)$ from above. Using $\bar u_i^\epsilon\leq
L_i(u^\epsilon)$ and Green's formula, we obtain
\begin{equation}\label{ex-preliminary}
 \begin{gathered}
 h_{i,\max}^{-1}\leq\int_M e^{u_i^\epsilon}\,dv_g\leq C_0,\qquad
 \overline{u_i^\epsilon}\leq C,\\
 \|u_i^\epsilon-\overline{u_i^\epsilon}\|_{W^{1,s}(M)}
                     \leq C_s,\qquad 1<s<2 .
 \end{gathered}
\end{equation}
Indeed, the right-hand sides of \eqref{ex-approx-system} are
bounded in $L^1$ and $\nabla_x\mathcal G(x,y)=O(d_g(x,y)^{-1})$
is uniformly bounded in $L^s$ with respect to $x$ for $s<2$.
See also \cite[Lemmas~2.1--2.2]{SZ2025I} and
\cite[Lemmas~2.1--2.2]{SZ2025II} for two components.

By \eqref{ex-L1-argument},
$(4\pi-\rho_i^\epsilon)L_i^0(u^\epsilon)\leq C$.
In particular the means are bounded from below whenever
$\rho_i<4\pi$. Passing to a subsequence, let
$e^{\overline{u_i^\epsilon}}\to\beta_i\geq0$ and put
\begin{equation}\label{ex-mean-alternatives}
 I=\{i:\beta_i=0\}\subseteq\{i:\rho_i=4\pi\},\qquad
 J=\{1,\ldots,N\}\setminus I .
\end{equation}
A critical index may belong to $J$.

The minimum values converge along the full sequence. Indeed, set
$m=\inf_{\mathcal H}J_\rho$, which is finite by \eqref{ex-L1-argument}.
For $\rho_i=4\pi$ we have $\rho_i^\epsilon-\rho_i<0$ and a uniform
upper bound for $\overline{u_i^\epsilon}$. For $\rho_i<4\pi$ the means
are bounded on both sides. Thus
\[
 J_{\rho^\epsilon}(u^\epsilon)
 =J_\rho(u^\epsilon)+\sum_i(\rho_i^\epsilon-\rho_i)\overline{u_i^\epsilon}
 \geq J_\rho(u^\epsilon)-C\sum_i|\rho_i^\epsilon-\rho_i|\geq m-o(1).
\]
For every fixed $w\in\mathcal H$, minimality gives
$\limsup_{\epsilon\to0}J_{\rho^\epsilon}(u^\epsilon)\leq J_\rho(w)$.
Taking the infimum over $w$ proves
\begin{equation}\label{ex-minimum-convergence}
 \lim_{\epsilon\to0}J_{\rho^\epsilon}(u^\epsilon)
 =\lim_{\epsilon\to0}J_\rho(u^\epsilon)=m .
\end{equation}
On the subsequence in \eqref{ex-mean-alternatives}, the terms
$(\rho_j^\epsilon-\rho_j)\overline{u_j^\epsilon}$ tend to zero
for $j\in J$. Those with $i\in I$ are eventually nonnegative,
so each $(4\pi-\rho_i^\epsilon)|\overline{u_i^\epsilon}|$ tends
to zero as well.

\smallskip
\noindent\emph{Localization by a single comparison.}
Let $v$ be any smooth admissible vector. Adding
$\sum_i\rho_i^\epsilon\log h_{i,\max}$ to both sides of
\eqref{ex-L1-argument} and dropping the nonnegative sum involving
$L_i^0$ gives
\begin{equation}\label{feas-localization}
 \sum_i\rho_i^\epsilon\log\left(h_{i,\max}
                    \int_Me^{u_i^\epsilon}\,dv_g\right)
 \leq-4\pi\log\vartheta_\rho(v)+o(1).
\end{equation}
Here we used $J_{\rho^\epsilon}(u^\epsilon)\leq
J_{\rho^\epsilon}(v)=J_\rho(v)+o(1)$, which holds after normalizing
$v$ by constants. Each summand on the left is nonnegative.
If $e^{u_i^\epsilon}\,dv_g\rightharpoonup h_i(p_i)^{-1}\delta_{p_i}$
with $h_i(p_i)>0$ for $i\in I$, retaining exactly these indices gives
\[
 4\pi\sum_{i\in I}\log\frac{h_{i,\max}}{h_i(p_i)}
          \leq -4\pi\log\vartheta_\rho(v).
\]
Since no factor exceeds one, we conclude that
\begin{equation}\label{feas-product}
 \prod_{i\in I}\frac{h_i(p_i)}{h_{i,\max}}\geq\vartheta_\rho(v),
 \qquad p_i\in\mathcal K_i(v)\quad(i\in I).
\end{equation}
We will use \eqref{feas-product} only after proving the stated
measure convergence. The subsequence is chosen independently of
$v$, so the conclusion holds for every smooth admissible $v$.

\subsection{Atoms of the unweighted measures}

For the minimizers we now use \eqref{ex-approximation}.
We reserve $I$ and $J$ for the sets in \eqref{ex-mean-alternatives}.
For general solutions we use the same partition according to
$\beta_i=0$ or $\beta_i>0$ without assuming that indices in $I$
are critical.
We introduce the mean-zero potentials
\begin{equation}\label{ex-potential-equations}
 U^\epsilon=A^{-1}(u^\epsilon-\overline{u^\epsilon}),\qquad
 -\Delta_g U_i^\epsilon=\rho_i^\epsilon(h_i e^{u_i^\epsilon}-1).
\end{equation}
By \eqref{ex-preliminary} and a diagonal extraction we may assume that
\begin{equation}\label{higher-sequence}
 e^{u_i^\epsilon}\,dv_g\rightharpoonup\mu_i,\qquad
 U^\epsilon\rightharpoonup H\quad\text{in }W^{1,s}(M)^N,\qquad
 G=AH,\qquad 1<s<2,
\end{equation}
where the first limit is in the sense of measures. Thus $G_i$ is
the weak limit of $u_i^\epsilon-\overline{u_i^\epsilon}$.

To identify the poles of $H_i$, we distinguish an atom of
$\mu_i$ from an atom of $h_i\mu_i$. An atom at a zero of $h_i$
would be invisible in the potential equation. In the scalar case
see Yang and the second author \cite{YZ2017} for nonnegative
weights, and the first author and Jingyong Zhu
\cite{SunJZ2024} and the second author \cite{Zhu2024}
for sign-changing weights. In the system a negative neighboring
weight contributes a positive source to $-\Delta_g u_i^\epsilon$.
We control all the negative weights near a point at once and then
use a one-sided estimate at the zeros.

\begin{lem}[Atoms and one-sided bounds]\label{prelim-localization}
Let $u^\epsilon$ be solutions of \eqref{ex-approx-system} satisfying
\eqref{ex-preliminary}, with $\rho_i^\epsilon\to\rho_i\in(0,4\pi]$.
We do not assume minimality or \eqref{ex-approximation}.
Take a subsequence with the limits $\beta_i,\mu_i,H_i,G_i$ as above
and let
\begin{equation}\label{123-safe-set}
 \nu=\sum_{j=1}^N\rho_j|h_j|\mu_j,
 \qquad S=\{p\in M:\nu(\{p\})\geq2\pi\}.
\end{equation}
Then $S$ is finite and
\begin{equation}\label{123-off-set}
 u_i^\epsilon-\overline{u_i^\epsilon}\longrightarrow G_i
                 \quad\text{in }C^\infty_{\mathrm{loc}}(M\setminus S).
\end{equation}
Moreover,
\begin{equation}\label{prelim-measure-decomposition}
 \mu_i=\beta_i e^{G_i}\,dv_g+
                    \sum_{p\in S}\mu_i(\{p\})\delta_p,
\end{equation}
and
\begin{equation}\label{123-positive-atoms}
 \mu_i(\{p\})>0\quad\Longrightarrow\quad h_i(p)>0 .
\end{equation}
If $\Sigma_i=\{p:\mu_i(\{p\})>0\}$, then
\begin{equation}\label{prelim-component-upper}
 u_i^\epsilon-\overline{u_i^\epsilon}\leq C_{K_0}
       \qquad\text{on each compact }K_0\subset M\setminus\Sigma_i.
\end{equation}
\end{lem}

\begin{proof}
\emph{Convergence away from $S$.}
Since $\nu$ is a finite measure, $S$ is finite. For $p\notin S$
choose a small disk $D$ about $p$ with $\nu(\partial D)=0$ and
$2\nu(D)+C|D|_g<4\pi$, where $C$ bounds the constant terms
in \eqref{ex-approx-system}. Then for some $\eta>0$ and all
sufficiently small $\epsilon$,
\[
 \int_D|\Delta_g u_i^\epsilon|\,dv_g
 \leq 2\sum_j\rho_j^\epsilon\int_D |h_j|e^{u_j^\epsilon}\,dv_g+C|D|_g
 \leq 4\pi-\eta.
\]
Let $v_i^\epsilon$ solve $-\Delta_gv_i^\epsilon=-\Delta_gu_i^\epsilon$
in $D$ with zero boundary values. In isothermal coordinates the
Brezis--Merle estimate \cite[Theorem~1]{BM1991} gives
\[
 \int_D e^{q|v_i^\epsilon|}\,dv_g\leq C
 \quad\text{if }q>1,\quad q(4\pi-\eta)<4\pi .
\]
As in \cite[Lemmas~2.7--2.8]{DJLW1997}, the harmonic functions
$u_i^\epsilon-\overline{u_i^\epsilon}-v_i^\epsilon$ are bounded in
$L^1(D)$ and hence uniformly bounded on smaller disks.
Since the means are bounded above, $e^{u_i^\epsilon}$ is locally
bounded in $L^q$. Interior $W^{2,q}$ estimates give local
$C^\alpha$ bounds for $u_i^\epsilon-\overline{u_i^\epsilon}$ for
some $\alpha>0$. Writing
$e^{u_i^\epsilon}=e^{\overline{u_i^\epsilon}}e^{u_i^\epsilon-\overline{u_i^\epsilon}}$
and iterating the estimates gives \eqref{123-off-set}. Thus
$\mu_i=\beta_i e^{G_i}\,dv_g$ off $S$, proving
\eqref{prelim-measure-decomposition}.

\smallskip
\noindent\emph{Simultaneous control of the negative weights.}
Fix $p\in S$ and suppose $\mathcal M=\{i:h_i(p)<0\}$ is nonempty.
Take a coordinate disk $D=B_\delta(p)$ with $\overline D\cap S=\{p\}$ so small
that the $h_j$ with $h_j(p)\ne0$ keep their sign on $\overline D$.
By \eqref{123-off-set}, all $u_j^\epsilon$ are bounded above
on $\partial D$. Let
\[
 -\Delta_g v^\epsilon=\sum_{h_j(p)=0}\rho_j^\epsilon |h_j|e^{u_j^\epsilon}
 \quad\text{in }D,\qquad v^\epsilon=0\quad\text{on }\partial D .
\]
The integral of the right-hand side is $O(\delta)$ by
\eqref{ex-preliminary}. We can fix $\delta$ so that this integral
is at most $\pi$. Then $v^\epsilon\geq0$ and
$\int_D e^{2v^\epsilon}\,dv_g\leq C_D$ by \cite[Theorem~1]{BM1991}.

Two negative neighbors can both contribute positive terms to
the equation for $u_i^\epsilon$. To estimate all indices in
$\mathcal M$ at once, put $z_i=i(N+1-i)/2$ for $0\leq i\leq N+1$.
Then $z_0=z_{N+1}=0$, $z_i>0$ for $1\leq i\leq N$, and
\[
 2z_i-\sum_{\substack{j\in\mathcal M\\j\sim i}}z_j
 \geq 2z_i-z_{i-1}-z_{i+1}=1\qquad (i\in\mathcal M).
\]
Put
\[
 T_i^\epsilon=u_i^\epsilon-v^\epsilon+
        \log\frac{\rho_i^\epsilon|h_i|}{z_i},\qquad i\in\mathcal M .
\]
The source of $v^\epsilon$ bounds the sum of the terms from
neighbors with $h_j(p)=0$. Those from neighbors with $h_j(p)>0$
are nonpositive. Since $\Delta_g\log|h_i|$ is bounded on $\overline D$
for $i\in\mathcal M$,
\begin{equation}\label{123-negative-block}
 -\Delta_g T_i^\epsilon\leq e^{v^\epsilon}
 \left(-2z_i e^{T_i^\epsilon}+
       \sum_{\substack{j\in\mathcal M\\j\sim i}}z_je^{T_j^\epsilon}\right)+C_D.
\end{equation}
If the maximum over $\overline D$ and $i\in\mathcal M$ is attained
in $D$ at index $i$, then
$2z_i-\sum_{j\in\mathcal M,\,j\sim i}z_j\geq1$ gives
\[
 0\leq-\Delta_g T_i^\epsilon\leq-e^{v^\epsilon+T_i^\epsilon}+C_D
 \leq-e^{T_i^\epsilon}+C_D .
\]
Together with the boundary bound this gives $u_i^\epsilon\leq v^\epsilon+C_D$
and hence
\begin{equation}\label{123-negative-integrability}
 \int_D e^{2u_i^\epsilon}\,dv_g\leq C_D,\qquad i\in\mathcal M .
\end{equation}
Thus $\mu_j$ has no atom where $h_j<0$. On $\{h_j\ge0\}$ the
multiplier $h_j^-$ vanishes, so $h_j^-\mu_j$ is atomless on $M$.

\smallskip
\noindent\emph{Zeros of the weights and the one-sided estimate.}
At a zero of $h_i$ we only need an upper bound for the positive
part of the source. Let $\widetilde u_i^\epsilon=u_i^\epsilon-\overline{u_i^\epsilon}$.
Then
\begin{equation}\label{123-positive-source}
 (-\Delta_g\widetilde u_i^\epsilon)^+\leq g_i^\epsilon
 :=2\rho_i^\epsilon h_i^+e^{u_i^\epsilon}
       +\sum_{j\sim i}\rho_j^\epsilon h_j^-e^{u_j^\epsilon}+C .
\end{equation}
If $h_i^+(p)\mu_i(\{p\})=0$, the weak limit of
$g_i^\epsilon\,dv_g$ has no atom at $p$, since $h_j^-\mu_j$
is atomless for every $j$.

For fixed $q>1$ choose a coordinate disk $D_r$ about such a
point so that $q\int_{D_r} g_i^\epsilon\,dv_g\leq2\pi$ for small $\epsilon$,
using the upper bound for weak convergence on $\overline D_r$.
Let $-\Delta_g b_i^\epsilon=g_i^\epsilon$ in $D_r$, with zero boundary
values. By the maximum principle and \cite[Theorem~1]{BM1991},
$b_i^\epsilon\geq0$ and $\int_{D_r}e^{q b_i^\epsilon}\,dv_g\leq C_{r,q}$.
Since $\widetilde u_i^\epsilon-b_i^\epsilon$ is subharmonic, we obtain
\[
 \sup_{D_{r/2}}(\widetilde u_i^\epsilon-b_i^\epsilon)
 \leq C_r\int_{D_r}(\widetilde u_i^\epsilon-b_i^\epsilon)^+\,dv_g
 \leq C_r\|\widetilde u_i^\epsilon\|_{L^1(M)}\leq C_r .
\]
It follows that
\begin{equation}\label{123-local-exponential-bound}
 \int_{D_{r/2}}e^{q\widetilde u_i^\epsilon}\,dv_g\leq C_{r,q}.
\end{equation}
Since the means are bounded above, this excludes an atom at $p$
and proves \eqref{123-positive-atoms}.

Covering $\{h_j\leq0\}$ by finitely many such disks with $q=2$
gives
\begin{equation}\label{prelim-negative-density}
 \|h_j^-e^{u_j^\epsilon}\|_{L^2(M)}\leq C .
\end{equation}
Now \eqref{123-local-exponential-bound} with $q=2$ also holds
locally off $\Sigma_i$. Thus $g_i^\epsilon$ is locally bounded in
$L^2$ there. Solving the same Dirichlet problem on a smaller disk,
we get an $L^\infty$ bound for $b_i^\epsilon$ by the $W^{2,2}$ estimate.
The subharmonic estimate above gives \eqref{prelim-component-upper}.
\end{proof}

An $H^1$ bound for one potential now suffices to rule out
concentration of its source. The distinction between $U_i^\epsilon$
and $u_i^\epsilon$ is important here, since a neighboring pole may
still contribute to $u_i^\epsilon-\overline{u_i^\epsilon}$.

\begin{lem}[Regular potentials]\label{lem-regular-potential}
Under the hypotheses of Lemma~\ref{prelim-localization}, if
$\|U_i^\epsilon\|_{H^1(M)}\leq C$, then $\Sigma_i=\varnothing$,
$\beta_i>0$, $u_i^\epsilon\leq C$ and
\begin{equation}\label{prelim-regular-potential-estimates}
 e^{u_i^\epsilon}\longrightarrow\beta_i e^{G_i}\quad\text{in }L^q(M),
 \qquad
 U_i^\epsilon\longrightarrow H_i\quad\text{in }W^{2,q}(M),
 \qquad 1<q<\infty .
\end{equation}
\end{lem}
\begin{proof}
Fix $p\in M$ and use an isothermal coordinate disk about $p$.
Let $\chi_\delta$ equal one for $r\leq\delta^2$, zero for
$r\geq\delta$, and $\log(\delta/r)/|\log\delta|$ in between.
Conformal invariance gives
\[
 \int_M|\nabla\chi_\delta|^2\,dv_g
 =\frac{2\pi}{|\log\delta|^2}\int_{\delta^2}^\delta\frac{dr}r
 =\frac{2\pi}{|\log\delta|}.
\]
Testing \eqref{ex-potential-equations} against $\chi_\delta$, we find
\[
 \rho_i^\epsilon\left|\int_M\chi_\delta(h_ie^{u_i^\epsilon}-1)\,dv_g\right|
 \leq\|\nabla U_i^\epsilon\|_2\|\nabla\chi_\delta\|_2
 \leq C|\log\delta|^{-1/2}.
\]
Let $\epsilon\to0$ first, using continuity of the cutoff, and then
$\delta\to0$. Dominated convergence gives $h_i(p)\mu_i(\{p\})=0$.
By \eqref{123-positive-atoms}, $\Sigma_i=\varnothing$.
Hence \eqref{prelim-component-upper} gives
$u_i^\epsilon\leq\overline{u_i^\epsilon}+C$ on $M$. The normalization
$1\leq h_{i,\max}\exp(\overline{u_i^\epsilon}+C)$ yields $\beta_i>0$.
By \eqref{123-off-set} and dominated convergence we have the
first limit in \eqref{prelim-regular-potential-estimates}.
The second follows from the mean-zero elliptic estimate in
\eqref{ex-potential-equations}, and
\[
 -\Delta_gH_i=\rho_i(\beta_i h_i e^{G_i}-1),\qquad \bar H_i=0.
\]
\end{proof}

\subsection{Concentration and local identities}

For the quantization of blow-up masses in multiples of $8\pi$
in the scalar case see Li and Shafrir \cite{LS1994}. Lin, Wei and
Zhang \cite[Proposition~3.1]{LWZ2015} proved a local Pohozaev
identity for the $A_N$ system with positive coefficients.
Without singular sources their masses $\sigma_i$ in (1-7)
correspond to $2t_i$ below. For two equations with sign-changing
weights we proved the identity in \cite[Lemma~2.6]{SZ2025II}.
Here we allow some of the means to stay bounded.
We denote the energy density by
$Q(\nabla v)=\frac12\sum_{i,j}a^{ij}\nabla v_i\cdot\nabla v_j$.

\begin{prop}[Local Pohozaev identity]\label{prelim-local-pohozaev}
Under the hypotheses of Lemma~\ref{prelim-localization}, let
$I=\{i:\beta_i=0\}$
and $J$ its complement. Fix $p\in S$. Suppose that for each $j\in J$,
$u_j^\epsilon\leq C$ and $U_j^\epsilon\to H_j$ in $C^1$ near $p$.
Put
\begin{equation}\label{123-scaled-masses}
 t_i(p)=\frac{\rho_i}{4\pi}h_i(p)\mu_i(\{p\}),
                    \qquad 1\leq i\leq N.
\end{equation}
Then $t_j(p)=0$ for $j\in J$, all the masses are nonnegative,
and
\begin{equation}\label{123-local-mass-identity}
 t(p)^T A t(p)=2\sum_{i=1}^N t_i(p),\qquad t(p)=(t_i(p))_{i=1}^N.
\end{equation}
For $i\in I$, the normalization also gives
\begin{equation}\label{123-mass-conservation}
                   \sum_{p\in S}t_i(p)=\frac{\rho_i}{4\pi}\leq1.
\end{equation}
\end{prop}

\begin{proof}
For $i\in I$ the measure $\mu_i$ is supported on $S$ by
\eqref{prelim-measure-decomposition}. Since
$\int_Mh_i\,d\mu_i=1$, we obtain \eqref{123-mass-conservation}.
Nonnegativity follows from \eqref{123-positive-atoms}, and the upper
bound for $u_j^\epsilon$ near $p$ gives $t_j(p)=0$ for $j\in J$.
Write $t=t(p)$.
Choose isothermal coordinates centered at $p$ with
$g=e^\psi|dx|^2$ and $\psi(0)=0$. Take $r_0>0$ so small that
$\overline{B_{r_0}}\cap S=\{p\}$ and the hypotheses for $j\in J$
hold on $\overline{B_{r_0}}$. Here $B_r=\{x:|x|<r\}$, and all
derivatives and boundary measures in these coordinates are
Euclidean.
Passing to the limit in \eqref{ex-potential-equations} gives
\[
 -\Delta_0 H_i=4\pi t_i(p)\delta_0-\rho_i e^\psi
                  \quad\text{in }B_{r_0},\qquad i\in I .
\]
Thus $H_i+2t_i(p)\log|x|$ is smooth for $i\in I$.
Since $H_j\in C^1$ for $j\in J$ and $G=AH$,
\begin{equation}\label{123-local-G}
 G_i(x)+2(At)_i\log|x|\ \text{extends to a }C^1\text{ function on }B_{r_0}.
\end{equation}

Write $\widetilde h_i=h_ie^\psi$. For
\[
 X^\epsilon=\sum_{i,j=1}^Na^{ij}(x\cdot\nabla u_j^\epsilon)\nabla u_i^\epsilon
             -x Q(\nabla u^\epsilon),
\]
symmetry of $A^{-1}$ and $\operatorname{div}x=2$ give
\begin{align*}
 \operatorname{div}X^\epsilon
 &=\sum_{i,j} a^{ij}\Delta_0 u_i^\epsilon(x\cdot\nabla u_j^\epsilon)\\
 &=\sum_i\rho_i^\epsilon\left(-\widetilde h_i\, x\cdot\nabla e^{u_i^\epsilon}
                         +e^\psi x\cdot\nabla u_i^\epsilon\right).
\end{align*}
Integrating by parts over $B_r$, with $\nu$ and $\tau$ the
unit normal and tangent to $\partial B_r$, gives
\begin{align}\label{123-pohozaev-before-limit}
 &\frac r2\int_{\partial B_r}\sum_{i,j}a^{ij}
  (\partial_\nu u_i^\epsilon\,\partial_\nu u_j^\epsilon
            -\partial_\tau u_i^\epsilon\,\partial_\tau u_j^\epsilon)\,ds\notag\\
 &=\sum_i\rho_i^\epsilon\left[
  \int_{B_r}(2\widetilde h_i+x\cdot\nabla\widetilde h_i)e^{u_i^\epsilon}\,dx
  -r\int_{\partial B_r}\widetilde h_i e^{u_i^\epsilon}\,ds
  +\int_{B_r}e^\psi x\cdot\nabla u_i^\epsilon\,dx\right].
\end{align}
The last integral is $O(r^{3-2/s})$ uniformly in $\epsilon$ by
\eqref{ex-preliminary}, for any fixed $1<s<2$.

For fixed $0<r<r_0$, let $\epsilon\to0$. If $i\in I$, the first
integral on the right with its coefficient tends to
$2\rho_i h_i(p)\mu_i(\{p\})=8\pi t_i(p)$, since
$x\cdot\nabla\widetilde h_i=0$ at $0$. The circle carries no
mass of $\mu_i$, and its boundary integral tends to zero by
\eqref{123-off-set} and $\overline{u_i^\epsilon}\to-\infty$.
For $j\in J$ the first two terms are $O(r^2)$ by the upper bound
near $p$. For all $i$ the last integral converges by weak
$W^{1,s}$ convergence of the centered functions to
$\int_{B_r}e^\psi x\cdot\nabla G_i\,dx=O(r^2)$, since
$x\cdot\nabla G_i$ is bounded by \eqref{123-local-G}.

On the circle the gradients converge to $\nabla G_i$.
By \eqref{123-local-G},
$\partial_\nu G_i=-2(At)_i/r+O(1)$ and $\partial_\tau G_i=O(1)$.
Thus the left-hand side tends to
\[
 \pi(2At)^TA^{-1}(2At)+O(r)=4\pi t^TAt+O(r).
\]
The flux involves the entire vector $At$. For example, if $N=3$ and
$t=(1,0,1)^T$, then $At=(2,-2,2)^T$ and the middle component
contributes even though its local mass vanishes. In general
$(At)_j$ may be nonzero when
$t_j=0$. Letting $r\to0$ gives $t^TAt=2\sum_i t_i$, which is
\eqref{123-local-mass-identity}.
\end{proof}

For the local Pohozaev route, the mass identity and the bounds
$0\leq t_i(p)\leq1$ also give
\begin{equation}\label{123-cube-identity}
 \sum_{i=1}^N t_i(p)(1-t_i(p))
       +\sum_{i=1}^{N-1}t_i(p)t_{i+1}(p)=0.
\end{equation}
This identity will be used only for the independent general-solution
conclusion below.

\subsection{Mass vectors and limiting potentials for minimizers}

We now return to normalized minimizers and suppose $I\ne\varnothing$.
To apply Proposition~\ref{prelim-local-pohozaev}, we need regularity
for all $j\in J$, including indices with $\rho_j=4\pi$.
For $B\subseteq\{1,\ldots,N\}$ we write $A_{BB}$ for the
principal submatrix on $B$.
The following projection will be used twice. We first take all
indices with diverging means. Once we have identified the poles,
we take the indices concentrating at a common point.

\begin{lem}[Projection and bounds for the regular potentials]\label{higher-projection-lemma}
For an $N$-tuple $\xi$ of tangent vectors set
$Q(\xi)=\tfrac12\langle A^{-1}\xi,\xi\rangle$. For each nonempty
$B\subseteq\{1,\ldots,N\}$ put
\[
 y=A^{-1}\xi,\qquad \eta_B=A_{BB}^{-1}\xi_B,\qquad\eta_{B^c}=0 .
\]
Then
\begin{equation}\label{higher-projection}
 2Q(\xi)=\langle A_{BB}^{-1}\xi_B,\xi_B\rangle
               +\langle A(y-\eta),y-\eta\rangle .
\end{equation}
For the minimizers in \eqref{higher-sequence}, if $I\ne\varnothing$,
then $\|U_j^\epsilon\|_{H^1(M)}\leq C$ for each $j\in J$, including
any $j$ with $\rho_j=4\pi$.
\end{lem}

\begin{proof}
With $y_0=y_{N+1}=0$ we have
$\langle Ay,y\rangle=\sum_{i=0}^N|y_{i+1}-y_i|^2$.
Thus $A$ and all its principal submatrices are positive definite.
Since $(A(y-\eta))_B=0$ and $\eta_{B^c}=0$, we have
$\langle A(y-\eta),\eta\rangle=0$. Expanding $\langle Ay,y\rangle$
gives \eqref{higher-projection}.

To prove the bound, take $B=I$ and $\xi=\nabla u^\epsilon$ in
\eqref{higher-projection}. Set $Z_I=A_{II}^{-1}u_I^\epsilon$
and $Z_J=0$, so that $\eta=\nabla Z$ and $(AZ)_I=u_I^\epsilon$.
Apply \eqref{ex-system-MT} to $AZ$. By Jensen's inequality the
terms indexed by $J$ on the left are nonnegative. Dropping them,
we obtain
\[
 E(AZ)+4\pi\sum_{i\in I}\overline{u_i^\epsilon}
 \ge 4\pi\sum_{i\in I}\log\int_Me^{u_i^\epsilon}\,dv_g
       -C_{\mathrm{MT}}\ge-C
\]
by \eqref{ex-preliminary}.
By \eqref{higher-projection},
\[
 2E(u^\epsilon)-2E(AZ)
 =\int_M\langle A\nabla(U^\epsilon-Z),\nabla(U^\epsilon-Z)\rangle\,dv_g
 \geq\lambda_{\min}(A)\|\nabla(U^\epsilon-Z)\|_2^2 .
\]
Since $\rho_i=4\pi$ for $i\in I$, the boundedness of the means
for $j\in J$ and \eqref{ex-minimum-convergence} give
$E(u^\epsilon)-E(AZ)\le C$. Hence
$\|\nabla(U^\epsilon-Z)\|_2\leq C$.
As $Z_J=0$ and $\bar U^\epsilon=0$, the desired bound follows
from Poincar\'e's inequality. If $J=\varnothing$, the remainder in
\eqref{higher-projection} for $B=I$ vanishes.
\end{proof}

\begin{prop}[Variational concentration and separation]
\label{variational-concentration}
Assume the hypotheses above for the normalized minimizing sequence and
suppose that $I\ne\varnothing$. Suppose also that, for $j\in J$,
$u_j^\epsilon$ is uniformly bounded above and
$U_j^\epsilon\to H_j$ in $C^1(M)$. Then, for every $i\in I$, there is
$p_i\in M_i^+$ such that
\[
 e^{u_i^\epsilon}\,dv_g\rightharpoonup h_i(p_i)^{-1}\delta_{p_i},
 \qquad h_i e^{u_i^\epsilon}\,dv_g\rightharpoonup\delta_{p_i},
\]
and $p_i\ne p_j$ whenever $i\sim j$.
\end{prop}

\begin{proof}
For $i\in I$ choose a measurable set $\Omega_i$ and write
\[
 m_i^\epsilon=\int_{\Omega_i}e^{u_i^\epsilon}\,dv_g,\qquad
 f_i^\epsilon=\frac{{\bf1}_{\Omega_i}e^{u_i^\epsilon}}{m_i^\epsilon},
 \qquad
 z_i^\epsilon(x)=4\pi\int_M\mathcal G(x,y)f_i^\epsilon(y)\,dv_g(y).
\]
Set $z_j^\epsilon=0$ for $j\in J$. We choose the sets so that
$m_i^\epsilon\geq c>0$. Jensen's inequality, integration by parts, and
\eqref{ex-system-MT} give
\[
 4\pi\bigl(\log m_i^\epsilon-\overline{u_i^\epsilon}\bigr)
 +2\int_M|\nabla z_i^\epsilon|^2\,dv_g
 -\int_M\nabla u_i^\epsilon\cdot\nabla z_i^\epsilon\,dv_g
 \leq \int_M|\nabla z_i^\epsilon|^2\,dv_g+C_{\mathrm{MT}}.
\]
Summing over $i\in I$ and completing the square in the Cartan energy
gives
\begin{equation}\label{variational-square}
 E(u^\epsilon-Az^\epsilon)+
 \sum_{i=1}^{N-1}\int_M\nabla z_i^\epsilon\cdot\nabla z_{i+1}^\epsilon\,dv_g
 \leq C_c .
\end{equation}
The constant is independent of the measurable sets. Since the Green
function is bounded below, every edge term in \eqref{variational-square}
is bounded above.

Take $p_i$ in the support of $\mu_i$. For a small ball
$\Omega_i=B_r(p_i)$, weak convergence gives a positive lower bound for
$m_i^\epsilon$ for all sufficiently small $\epsilon$. On a compact set
away from $p_i$, $z_i^\epsilon$ is bounded above. The scalar
Moser--Trudinger inequality applied to $u^\epsilon-Az^\epsilon$,
whose means are $\overline{u^\epsilon}$, then gives uniform
exponential integrability away from $p_i$. Hence $\mu_i$ has no mass
away from $p_i$. Because $\int_Mh_i\,d\mu_i=1$ and $h_i$ is continuous,
this yields $h_i(p_i)>0$ and the two asserted weak limits.

Finally take $\Omega_i=M$ for all $i\in I$. If $p_i=p_{i+1}$ for an
adjacent pair, choose a small ball around this point. Both normalized
densities carry a fixed positive mass in the ball, while
\[
 \mathcal G(x,y)\geq \frac1{2\pi}\log(1/r)-C
 \qquad (x,y\in B_r(p_i)).
\]
The corresponding edge term in \eqref{variational-square} tends to
$+\infty$ as $r\downarrow0$, a contradiction. This proves the
separation.
\end{proof}

By Lemma~\ref{lem-regular-potential}, for $j\in J$ we have
$u_j^\epsilon\leq C$ and $U_j^\epsilon\to H_j$ in $C^{1,\alpha}(M)$
for every $0<\alpha<1$. We now apply Proposition~\ref{variational-concentration}
to the minimizing sequence. The local Pohozaev proposition remains
available for the general-solution statement below.

Thus, by \eqref{prelim-measure-decomposition} and
\eqref{123-positive-atoms}, there is a unique $p_i\in M_i^+$ for each
$i\in I$ and
\begin{equation}\label{common-atom}
 e^{u_i^\epsilon}\,dv_g\rightharpoonup h_i(p_i)^{-1}\delta_{p_i},
 \qquad h_i e^{u_i^\epsilon}\,dv_g\rightharpoonup\delta_{p_i},
 \qquad h_i(p_i)\geq C_0^{-1}.
\end{equation}
In particular, adjacent indices have distinct concentration points and
$S=\{p_i:i\in I\}$ by \eqref{123-safe-set}.

For $i\in I$, \eqref{prelim-component-upper} and
$\overline{u_i^\epsilon}\to-\infty$ give
\begin{equation}\label{123-local-density-decay}
 e^{u_i^\epsilon}\longrightarrow0
          \quad\text{locally uniformly on }M\setminus\{p_i\}.
\end{equation}
By \eqref{ex-preliminary} and compact embedding, $U_i^\epsilon\to H_i$
in every finite $L^q(M)$. Interior estimates in
\eqref{ex-potential-equations} therefore give
\begin{equation}\label{123-local-potential-convergence}
 U_i^\epsilon\longrightarrow H_i
     \quad\text{in }C^{1,\alpha}_{\mathrm{loc}}(M\setminus\{p_i\}),
     \qquad 0<\alpha<1 .
\end{equation}
For $j\in J$ put $F_j=\beta_j h_j e^{G_j}$. We have
\begin{equation}\label{limiting-potentials}
 \begin{aligned}
 -\Delta_g H_i&=4\pi(\delta_{p_i}-1),&&i\in I,\\
 -\Delta_g H_j&=\rho_j(F_j-1),\qquad \int_M F_j\,dv_g=1,&&j\in J,
 \end{aligned}
 \qquad G=AH,\quad\bar H=0 .
\end{equation}
In isothermal coordinates at $p_i$, $i\in I$, $H_i+2\log r$ is
smooth. Thus $e^{-H_i}$ extends smoothly across $p_i$ with a zero
of order two. In the regular equations we have
\[
 F_j=\beta_j h_j e^{2H_j}\prod_{i\sim j}e^{-H_i}.
\]
For $j\in J$ the factors contributed by indices in $I$ are
therefore smooth, even if both neighbors have the same pole.
Starting from $H_j\in C^{1,\alpha}$ and bootstrapping the equations
for the regular indices gives $H_j,F_j\in C^\infty(M)$ for $j\in J$.
For $i\in I$ and $j\sim i$, either $j\in J$ and $F_j(p_i)=0$,
or $j\in I$ and $p_j\ne p_i$. In both cases
\begin{equation}\label{neighbor-trace}
 \Delta_gH_j(p_i)=\rho_j .
\end{equation}

When all the means tend to $-\infty$, this description of the
masses also holds for solutions as in Lemma~\ref{prelim-localization}
without minimality. Indeed, $J=\varnothing$, so
Proposition~\ref{prelim-local-pohozaev} applies without any
additional bounds. By \eqref{123-cube-identity} the sum in
\eqref{123-mass-conservation} is an integer in $(0,1]$.
Thus $\rho_i=4\pi$ for each $i$, and \eqref{common-atom} and the
separation of adjacent poles follow as above.

\section{The energy lower bound at concentration}\label{sec-comparison}
Assume that $I$ in \eqref{ex-mean-alternatives} is nonempty.
We first describe the profile and determine the equation satisfied
by each pole. To estimate the energy from below, we shall use
only the limiting masses and convergence away from the poles.

\subsection{Profiles, locations, and the fixed-disk lower bound}

For each $i\in I$ put
\[
 V_i^\epsilon=\sum_{j\sim i}U_j^\epsilon,\qquad
 V_i=\sum_{j\sim i}H_j .
\]
Since adjacent poles are distinct, \eqref{prelim-regular-potential-estimates}
and \eqref{123-local-potential-convergence} give $V_i^\epsilon\to V_i$
in $C^1$ near $p_i$. By \eqref{neighbor-trace},
\begin{equation}\label{sc-neighbor-laplacian}
 \Delta_gV_i(p_i)=\sum_{j\sim i}\rho_j .
\end{equation}
For two equations with unit weights and one concentrating
component, Li and Li \cite[Section~2]{LL2005} obtained
the corresponding limiting system. As in
\cite[Sections~3--4]{LL2005} and \cite[Section~5]{JLW2006},
we add the neighboring potentials to obtain a scalar equation.

Fix $i\in I$, put $p=p_i$ and take isothermal coordinates
$g=e^{\psi_i}|dx|^2$ with $x(p)=0$, $\psi_i(0)=0$.
We use the same coordinates for coincident poles. An adjacent
potential always has a regular limit in this chart after the disk
has been chosen sufficiently small. Since
$u_i^\epsilon+V_i^\epsilon=\overline{u_i^\epsilon}+2U_i^\epsilon$, we have
\begin{equation}\label{sc-scalar-reduction}
w_i^\epsilon=u_i^\epsilon+V_i^\epsilon,\qquad
-\Delta_gw_i^\epsilon
 =2(4\pi-\epsilon)\left(h_ie^{-V_i^\epsilon}e^{w_i^\epsilon}-1\right).
\end{equation}
Let $x_i^\epsilon$ be a maximum point of $u_i^\epsilon$ and set
$m_i^\epsilon=u_i^\epsilon(x_i^\epsilon)$, $r_i^\epsilon=e^{-m_i^\epsilon/2}$.
By \eqref{common-atom} and \eqref{prelim-component-upper},
$m_i^\epsilon\to+\infty$ and $x_i^\epsilon\to p$. We have
\begin{equation}\label{sc-bubble}
u_i^\epsilon(x_i^\epsilon+r_i^\epsilon y)-m_i^\epsilon
 \longrightarrow-2\log(1+\pi h_i(p)|y|^2)
 \quad\hbox{in }C^1_{\mathrm{loc}}(\mathbb R^2).
\end{equation}
Indeed, put $z^\epsilon(y)=w_i^\epsilon(x_i^\epsilon+r_i^\epsilon y)-w_i^\epsilon(x_i^\epsilon)$.
On each fixed ball, $z^\epsilon$ is bounded above by the oscillation of
$V_i^\epsilon$ on the corresponding shrinking disk. Its Laplacian is
uniformly bounded there by \eqref{sc-scalar-reduction} and
$(r_i^\epsilon)^2e^{m_i^\epsilon}=1$. On $B_{2L}$ let $v^\epsilon$
solve $\Delta_0v^\epsilon=\Delta_0z^\epsilon$ with zero boundary values.
A quadratic barrier gives $\|v^\epsilon\|_\infty\le C_L$. The harmonic
function $z^\epsilon-v^\epsilon$ is bounded above, and its value at
zero is bounded since $z^\epsilon(0)=0$. Applying Harnack's inequality
to a constant minus this harmonic function gives a uniform lower bound
on $B_L$. Interior $W^{2,q}$ estimates with $q>2$ now give local
$C^1$ convergence along a subsequence. The rescaled difference
$V_i^\epsilon(x_i^\epsilon+r_i^\epsilon y)-V_i^\epsilon(x_i^\epsilon)$ tends to zero in
$C^1$ on compact sets. The limit therefore satisfies
$-\Delta_0 z=8\pi h_i(p)e^z$ and $z(0)=\max z=0$.
For each fixed $L$, the change of variables
$x=x_i^\epsilon+r_i^\epsilon y$ and the identity
$(r_i^\epsilon)^2e^{m_i^\epsilon}=1$ bound
$\int_{B_L}e^z\,dy$ by a constant independent of $L$, by
\eqref{ex-preliminary} and the local bounds on the conformal factor.
Hence $\int_{\mathbb R^2}e^z\,dy<\infty$.
Applying the classification of Chen and Li \cite{ChenLi1991}
to $z+\log(8\pi h_i(p))$, we get
\[
 8\pi h_i(p)e^{z(y)}
 =\frac{8\lambda^2}{(1+\lambda^2|y-y_0|^2)^2}.
\]
Since $z(0)=\max z=0$, we have $y_0=0$ and $\lambda^2=\pi h_i(p)$.
Every subsequential limit is therefore the same, proving
\eqref{sc-bubble}. For the classification of
finite-mass solutions of the open Toda system on $\mathbb R^2$,
see Jost and Wang \cite{JW2002}. Here the scalar profile accounts
for the entire unweighted mass. Indeed, by \eqref{sc-bubble},
\[
 \lim_{L\to\infty}\lim_{\epsilon\to0}
 \int_{B_{Lr_i^\epsilon}(x_i^\epsilon)} e^{u_i^\epsilon}\,dv_g
 =\int_{\mathbb R^2}\frac{dy}{(1+\pi h_i(p)|y|^2)^2}
 =\frac{1}{h_i(p)},
\]
which agrees with \eqref{common-atom}.

Write
\begin{equation}\label{sc-local-data}
\begin{aligned}
 H_i&=-2\log r+W_i(x), &&W_i(x)=B_i+\Lambda_i\cdot x+O(r^2),\\
 G_i&=-4\log r+A_i+O(r), &&A_i=2B_i-V_i(p).
\end{aligned}
\end{equation}
Here $r=|x|$ and $W_i=H_i+2\log r$ is smooth. The constants $B_i$ and
$A_i$ are independent of the normalized chart, since a change
of such coordinates has orthogonal differential at the origin.
The concentration point satisfies
\begin{equation}\label{sc-location}
 P_i:=\nabla_0(\log h_i+\psi_i-V_i)(0)+2\Lambda_i=0.
\end{equation}
Take $\delta$ small enough that $h_i>0$ on $\overline{B_\delta}$
and write $w=w_i^\epsilon$. Multiplying \eqref{sc-scalar-reduction}
in local coordinates by $\partial_a w$, $a=1,2$, gives
\begin{align}\label{sc-translation-identity}
 &\frac1{2(4\pi-\epsilon)}
 \int_{\partial B_\delta}
  \left(\partial_\nu w\,\partial_a w-\tfrac12|\nabla_0w|^2\nu_a\right)ds_0
 \notag\\
 &\quad=-\int_{\partial B_\delta}h_i e^{\psi_i+u_i^\epsilon}\nu_a\,ds_0
     +\int_{B_\delta}e^{\psi_i}\partial_aw\,dx
 \notag\\
 &\qquad\quad+\int_{B_\delta}
       \partial_a(\log h_i+\psi_i-V_i^\epsilon)
                            h_i e^{\psi_i+u_i^\epsilon}\,dx .
\end{align}
The first term on the right tends to zero by
\eqref{123-local-density-decay}, and the second is
$O(\delta^{2-2/s})$ by \eqref{ex-preliminary}. By \eqref{common-atom}
and the $C^1$ convergence of $V_i^\epsilon$, the last term tends to
$\partial_a(\log h_i+\psi_i-V_i)(0)$. On the circle,
$\nabla_0 w\to 2\nabla_0 H_i=-4\nu/\delta+2\Lambda_i+O(\delta)$.
The integrand on the left therefore tends to
\[
 8\delta^{-2}\nu_a-8\delta^{-1}(\Lambda_i)_a+O(1).
\]
Thus the left-hand side of \eqref{sc-translation-identity} tends
to $-2(\Lambda_i)_a+O(\delta)$. Letting $\delta\to0$ gives
\eqref{sc-location}.

For the limiting data in \eqref{limiting-potentials} and
\eqref{sc-local-data}, put
\begin{align}\label{ex-common-level}
 \mathcal B_I={}&-4\pi\sum_{i\in I}
 \left(1+\log\pi+\log h_i(p_i)+\tfrac12 A_i\right)
 \notag\\
 &+\sum_{j\in J}\rho_j\left(\log\beta_j
                 +\tfrac12\int_M G_jF_j\,dv_g\right).
\end{align}
We prove $m\geq\mathcal B_I$. For the scalar lower bound see
Ding, Jost, Li and Wang \cite{DJLW1997}. Li and Li
\cite[Sections~3--4]{LL2005} used a capacity estimate for two
components. See also \cite[Section~3]{SZ2025I},
\cite[Section~3]{SZ2025II} and, for the Toda flow with one
critical parameter, \cite[Theorem~8.1]{LSW2026}.

\smallskip
\noindent\emph{The estimate on a fixed disk.}
Choose disjoint coordinate disks $B_\delta(p)$, $p\in S$, with
the coordinates fixed in \eqref{sc-local-data}. We use Onofri's
inequality on a disk, in the form given by Iula and Mancini
\cite[Proposition~1.1 and Appendix~A]{IM2017}. After rescaling,
it reads
\[
 \log\left(\frac1{\pi\delta^2}\int_{B_\delta}e^v\,dx\right)
 \leq 1+\frac1{16\pi}\int_{B_\delta}|\nabla_0v|^2\,dx,
 \qquad v\in H^1_0(B_\delta).
\]
Fix $i\in I$, write $B_\delta=B_\delta(p_i)$ and set
$\gamma_i^\epsilon=\max_{\partial B_\delta}u_i^\epsilon$.
We apply this inequality to $(u_i^\epsilon-\gamma_i^\epsilon)^+$.
Since $u_i^\epsilon\leq \gamma_i^\epsilon+(u_i^\epsilon-\gamma_i^\epsilon)^+$
and truncation does not increase the Dirichlet integral, we get
\[
 \frac14\int_{B_\delta}|\nabla u_i^\epsilon|^2\,dv_g
   +4\pi\overline{u_i^\epsilon}
 \geq 4\pi\left(
 \log\frac{\int_{B_\delta}e^{u_i^\epsilon}\,dx}{\pi\delta^2}
 -1-\gamma_i^\epsilon+\overline{u_i^\epsilon}\right).
\]
For fixed $\delta$, \eqref{common-atom} and $\psi_i(0)=0$ give
$\int_{B_\delta}e^{u_i^\epsilon}\,dx\to h_i(p_i)^{-1}$
since $dx=e^{-\psi_i}dv_g$ and the limit measure gives no mass
to the boundary. By \eqref{123-off-set} and \eqref{sc-local-data},
\[
 \gamma_i^\epsilon-\overline{u_i^\epsilon}\longrightarrow
 \max_{\partial B_\delta}G_i=-4\log\delta+A_i+O(\delta).
\]
Consequently, for some $C$ independent of $\delta$,
\begin{align}\label{sc-disk-lower}
 &\liminf_{\epsilon\to0}\left(
 \frac14\int_{B_\delta(p_i)}|\nabla u_i^\epsilon|^2\,dv_g
                +4\pi\overline{u_i^\epsilon}\right)\notag\\
 &\qquad\geq8\pi\log\delta
       -4\pi\bigl(1+\log\pi+\log h_i(p_i)+A_i\bigr)-C\delta .
\end{align}

\smallskip
\noindent\emph{Common poles and the exterior energy.}
For each $p\in S$ take $B=\{i\in I:p_i=p\}$ in
\eqref{higher-projection}. By \eqref{123-cube-identity}, no two
indices in $B$ are adjacent. Hence $A_{BB}=2\,\mathrm{Id}$ and
\[
 Q(\nabla u^\epsilon)\geq\frac14\sum_{i\in B}|\nabla u_i^\epsilon|^2
                 \quad\text{on }B_\delta(p).
\]
We integrate over each disk once. With
$\Omega_\delta=M\setminus\bigcup_{p\in S}B_\delta(p)$ we obtain
\begin{equation}\label{123-localized-energy}
 E(u^\epsilon)\geq\frac14\sum_{i\in I}
       \int_{B_\delta(p_i)}|\nabla u_i^\epsilon|^2\,dv_g
       +\int_{\Omega_\delta}Q(\nabla u^\epsilon)\,dv_g .
\end{equation}
By \eqref{123-off-set} the last integral tends to
$\int_{\Omega_\delta}Q(\nabla G)\,dv_g$.
To compute this limit and the energy of the comparison functions
in Section~\ref{sec-tests}, we use the same Dirichlet integrals.

Since $G=AH$, we have
\[
 Q(\nabla G)=\sum_{k=1}^N|\nabla H_k|^2
           -\sum_{k=1}^{N-1}\nabla H_k\cdot\nabla H_{k+1}.
\]
Fix $i\in I$ and omit the index. We compute the contribution of
$H=-2\log r+W$ by a formula that we shall also use in
Section~\ref{sec-tests}. For $w\in C^1([0,R])$ with
$w(R)=-2\log R$, let $\Phi=W+w(r)$ in $B_R$ and $\Phi=H$
outside $B_R$. Then
\begin{equation}\label{radial-energy}
 \int_M|\nabla\Phi|^2\,dv_g+8\pi\bar\Phi
 =4\pi B-8\pi\log R+2\pi\int_0^R|w'(r)|^2r\,dr .
\end{equation}
Indeed, put $\zeta=\Phi-H$. Since $\bar H=0$ and
$\Delta_0W=4\pi e^\psi$, we have
\begin{align*}
 \int_M\nabla H\cdot\nabla\Phi\,dv_g
   &=4\pi\bigl(B+w(0)-\bar\Phi\bigr),\\
 \int_{B_R}\nabla_0\zeta\cdot\nabla_0W\,dx
   &=-4\pi\bar\Phi,\\
 \int_{B_R}\nabla_0\zeta\cdot\nabla_0w\,dx
   &=2\pi\int_0^R|w'(r)|^2r\,dr+4\pi\bigl(w(R)-w(0)\bigr).
\end{align*}
For the first two identities we integrate by parts outside $B_s$
and let $s\downarrow0$. The inner boundary terms tend to
$4\pi\Phi(0)$ and zero, respectively, since
$\zeta=O(|\log s|)$ on $\partial B_s$. The last identity follows
from $\partial_r\zeta=w'(r)+2/r$. Adding gives \eqref{radial-energy}.

Take $R=\delta$ and $w\equiv-2\log\delta$. In $B_\delta$ we
have $\zeta=2\log(r/\delta)$, so $\bar\Phi=O(\delta^2)$.
The energy of $W$ in the disk is also $O(\delta^2)$. Hence
\begin{equation}\label{sc-finite-part}
 \int_{M\setminus B_\delta(p_i)}|\nabla H_i|^2\,dv_g
    =-8\pi\log\delta+4\pi B_i+o_\delta(1).
\end{equation}
Deleting the disks at the other points changes this integral
by $O(\delta^2)$.

Every mixed integrand is in $L^1(M)$, since adjacent indices have
no common pole. For $i\in I$ and $k\sim i$ we have
\begin{equation}\label{green-pairing}
 \int_M\nabla H_i\cdot\nabla H_k\,dv_g=4\pi H_k(p_i).
\end{equation}
In fact, on $\Omega_\delta$ the boundary term at $p_i$ tends to
$4\pi H_k(p_i)$, since $H_k$ is smooth there. All other boundary
terms are $O(\delta|\log\delta|)$ and the volume term tends to
$-4\pi\bar H_k=0$. Similarly, for $j\in J$, the smoothness of
$H_j$ and $\bar G_j=0$ give
$\int_M\nabla G_j\cdot\nabla H_j\,dv_g=\rho_j\int_M G_j F_j\,dv_g$.
Counting each neighboring pair with coefficient $-1/2$ at each
endpoint, we obtain
\begin{align}\label{regular-pairing}
 &\sum_{j\in J}\int_M|\nabla H_j|^2\,dv_g
  -\sum_{k=1}^{N-1}\int_M\nabla H_k\cdot\nabla H_{k+1}\,dv_g\notag\\
 &\quad=\frac12\sum_{j\in J}\int_M\nabla G_j\cdot\nabla H_j\,dv_g
       -\frac12\sum_{i\in I}\int_M\nabla H_i\cdot\nabla V_i\,dv_g\notag\\
 &\quad=\frac12\sum_{j\in J}\rho_j\int_M G_j F_j\,dv_g
                        -2\pi\sum_{i\in I}V_i(p_i).
\end{align}
By \eqref{sc-finite-part}, \eqref{regular-pairing} and
$A_i=2B_i-V_i(p_i)$,
\begin{equation}\label{sc-common-exterior}
\begin{aligned}
 \int_{\Omega_\delta}Q(\nabla G)\,dv_g
 &=-8\pi|I|\log\delta+2\pi\sum_{i\in I}A_i\\
 &\quad+\frac12\sum_{j\in J}\rho_j\int_MG_jF_j\,dv_g+o_\delta(1).
\end{aligned}
\end{equation}
At a common pole we delete one disk and use \eqref{sc-finite-part}
once for each index concentrating there.

We add $\sum_i\rho_i\overline{u_i^\epsilon}$ to
\eqref{123-localized-energy} and let $\epsilon\to0$.
For $j\in J$ we have $\overline{u_j^\epsilon}\to\log\beta_j$.
The terms in $\log\delta$ in \eqref{sc-disk-lower} and
\eqref{sc-common-exterior} cancel, leaving $-2\pi A_i$ for
the contribution of $A_i$ at each index $i\in I$. Letting
$\delta\downarrow0$ and using \eqref{ex-minimum-convergence}, we get
\begin{equation}\label{ex-common-lower}
                          m\geq\mathcal B_I .
\end{equation}

\section{Independent scales and existence}\label{sec-tests}

\begin{prop}[Concentration level and independent scales]\label{higher-independent}
Suppose $I$ in \eqref{ex-mean-alternatives} is nonempty.
Then $m=\mathcal B_I$ with $\mathcal B_I$ given by
\eqref{ex-common-level}. For the fixed limiting data, there are
constants $C>0$ and $\tau_*>0$ such that the functions
$\phi=A\Phi$ constructed in \eqref{sc-patch} and
\eqref{common-test} are admissible for all
$\boldsymbol\tau\in(0,\tau_*)^I$ and satisfy
\begin{equation}\label{higher-independent-expansion}
 \left|J_\rho(\phi)-\mathcal B_I
       +\sum_{i\in I}\mathcal D_i(p_i;\rho)\tau_i^2\log\frac1{\tau_i^2}
 \right|\leq C\sum_{i\in I}\tau_i^2 .
\end{equation}
The constants are independent of all ratios $\tau_i/\tau_k$,
including when $p_i=p_k$. In particular,
\begin{equation}\label{higher-component-sign}
 \mathcal D_i(p_i;\rho)\leq0\qquad (i\in I).
\end{equation}
\end{prop}

\subsection{Comparison functions and independent scales}

For the scalar comparison and its use in the two-component system,
see \cite{DJLW1997}, \cite[Sections~5--6]{LL2005},
\cite[Section~4]{SZ2025I} and \cite[Section~4]{SZ2025II}.
For one critical parameter in the Toda flow see
\cite[Theorem~9.1]{LSW2026}. We modify only the logarithmic
singularity of each $H_i$. This choice gives an exact cancellation
in the sum of the Dirichlet integral and the mean.

Choose disjoint coordinate disks $D_p$ about the distinct poles
so that $h_i>0$ on $\overline{D_p}$ whenever $p_i=p$.
For the moment fix $i\in I$ and suppress the index.
In the coordinates of \eqref{sc-local-data}, write
\[
 H=-2\log r+W,\qquad W(0)=B,\qquad \nabla_0 W(0)=\Lambda.
\]
The function $W$ is smooth, and
$\Delta_0 W=4\pi e^\psi$, $\Delta_0\psi=-2Ke^\psi$.
For $0<\tau<1$ put $R=\sqrt\tau$ and $S_\tau=1+\pi/\tau$.
Choose $\tau$ so small that $\overline{B_R}\subset D_p$, and set
\begin{equation}\label{sc-patch}
 \Phi=\begin{cases}
 W+\displaystyle\log\frac{\pi+\tau}{\tau^2+\pi r^2},&r<R,\\[5pt]
 H,&\text{on }M\setminus B_R .
 \end{cases}
\end{equation}
At $r=R$ the logarithm equals $-2\log R$. Thus $\Phi\in H^1(M)$.
The difference $\zeta=\Phi-H$ is supported in $\overline{B_R}$ and
\begin{equation}\label{sc-correction}
 0\leq-\zeta=\log\frac{\tau^2+\pi r^2}{(\pi+\tau)r^2}
 \leq\frac{\tau^2}{\pi r^2}\qquad(0<r<R).
\end{equation}

For $w(r)=\log((\pi+\tau)/(\tau^2+\pi r^2))$, the substitution
$y=\pi r^2/\tau^2$ gives
\[
 2\pi\int_0^R|w'(r)|^2r\,dr
   =4\pi\int_0^{\pi/\tau}\frac{y}{(1+y)^2}\,dy
   =4\pi(\log S_\tau-1+S_\tau^{-1}).
\]
It follows from \eqref{radial-energy} that
\begin{align}\label{sc-self-energy}
 \int_M|\nabla\Phi|^2\,dv_g+8\pi\bar\Phi
 &=4\pi B-8\pi\log R+4\pi(\log S_\tau-1+S_\tau^{-1})\notag\\
 &=8\pi\log S_\tau+4\pi(B-1-\log\pi)+O(\tau^2).
\end{align}
The last equality follows from
$\log(\pi+\tau)-\tau/(\pi+\tau)=\log\pi+O(\tau^2)$.

We now take $\Phi_i$ as in \eqref{sc-patch} with an independent
scale $\tau_i$ for each $i\in I$. Put
\begin{equation}\label{common-test}
 \Phi_j=H_j\quad(j\in J),\qquad
 \phi=A\Phi,\qquad \zeta_k=\Phi_k-H_k\quad(1\leq k\leq N).
\end{equation}
We write $R_i=\sqrt{\tau_i}$, $S_i=1+\pi/\tau_i$ and
$D_i'=B_{R_i}(p_i)$. Choose $\tau_*>0$ so that
$\overline{D_i'}\subset D_{p_i}$ for every $0<\tau_i<\tau_*$.
All estimates below hold for all such choices of scales, after
decreasing $\tau_*$ if necessary. Constants may depend on $N$,
the limiting data and the fixed coordinate disks.

For every $k$ put $V_k=\sum_{\ell\sim k}H_\ell$ and
$I_k=\{i\in I:i\sim k\}$. Compare the two integrals
\[
 M_k=\int_M h_k e^{2\Phi_k}\prod_{\ell\sim k}e^{-\Phi_\ell}\,dv_g,
 \qquad
 \widehat M_k=\int_M h_k e^{2\Phi_k-V_k}\,dv_g .
\]
Thus $M_k=\int_M h_k e^{\phi_k}\,dv_g$, while $\widehat M_k$
depends at most on the scale of $k$. For $j\in J$ we have
$\widehat M_j=\beta_j^{-1}>0$ by \eqref{limiting-potentials}.

Fix $i\in I$. In $\widehat M_i$ the integral outside the fixed
disk $D_{p_i}$ is $O(1)$ since $\Phi_i=H_i$ there and $e^{-V_i}$
is bounded. In $D_{p_i}=B_{r_0}$, suppress the index again and put
\[
 f(x)=\frac{h(x)}{h(p)}\exp\{\psi(x)+2(W(x)-B)-V(x)+V(p)\}.
\]
Then $f(0)=1$ and $\nabla_0\log f(0)=P_i$ by \eqref{sc-location}.
By \eqref{sc-neighbor-laplacian} we have
\[
 \Delta_0 f(0)=\Delta_g\log h(p)-2K(p)+8\pi-\Delta_g V(p)+|P_i|^2
             =\mathcal D_i(p_i;\rho)+|P_i|^2 .
\]
We retain $|P_i|^2$ for the comparison at arbitrary triples in
Section~\ref{sec-triples}. Write $a=\Delta_0 f(0)/4$.
The circular average of $f$ is $1+ar^2+O(r^4)$.
Since $A_i=2B_i-V_i(p_i)$, the two parts of \eqref{sc-patch} give
\begin{align}\label{sc-local-masses}
 \frac{\widehat M_i}{h_i(p_i)e^{A_i}}
 &=2\pi(\pi+\tau)^2\int_0^R
          \frac{1+ar^2}{(\tau^2+\pi r^2)^2}\,r\,dr\notag\\
 &\quad+2\pi\int_R^{r_0}\frac{1+ar^2}{r^3}\,dr+O(1).
\end{align}
Indeed, the remainders are bounded by a constant times
$\int_0^R r^5(\tau^2+\pi r^2)^{-2}\,dr+\int_R^{r_0}r\,dr$.
The constant terms give $\pi(\pi+\tau)/\tau^2$ and
$\pi/\tau+O(1)$, whose sum is $S_\tau^2+O(1)$.
For the quadratic terms we use
\begin{align*}
 2\pi(\pi+\tau)^2\int_0^R\frac{r^3\,dr}{(\tau^2+\pi r^2)^2}
 &=\frac{(\pi+\tau)^2}{\pi}(\log S_\tau-1+S_\tau^{-1})
   =\pi\log S_\tau+O(1),\\
 2\pi\int_R^{r_0}\frac{dr}r&=\pi\log(1/\tau)+O(1).
\end{align*}
Consequently,
\[
 \frac{\widehat M_i}{h_i(p_i)e^{A_i}}
 = S_i^2+\frac{\pi}{4}\bigl(\mathcal D_i(p_i;\rho)+|P_i|^2\bigr)
                         \log\frac1{\tau_i^2}+O(1).
\]
In particular, $\widehat M_i\ge c\tau_i^{-2}$ for some $c>0$.
Since $S_i^{-2}=\tau_i^2/\pi^2+O(\tau_i^3)$ and
$\tau_i^4\log^2(1/\tau_i)=o(\tau_i^2)$, taking logarithms gives
\begin{align}\label{sc-active-log}
 \log\widehat M_i
 &=2\log S_i+\log h_i(p_i)+A_i\notag\\
 &\quad+\frac{\mathcal D_i(p_i;\rho)+|P_i|^2}{4\pi}
                 \tau_i^2\log\frac1{\tau_i^2}+O(\tau_i^2).
\end{align}

It remains to bound the effect of changing the neighboring
potentials. For $i\in I$ put $d_i=e^{-\Phi_i}-e^{-H_i}$.
It vanishes outside $D_i'$. In $D_i'$, with $W_i=H_i+2\log r$,
\[
 d_i=e^{-W_i}\frac{\tau_i^2-\tau_i r^2}{\pi+\tau_i}.
\]
Since $r^2\leq\tau_i$ and $|D_i'|_g=O(\tau_i)$, we have
\begin{equation}\label{higher-factor-bounds}
 \|d_i\|_\infty\leq C\tau_i^2,\qquad \|d_i\|_1\leq C\tau_i^3 .
\end{equation}
In particular, the factors
$e^{-\Phi_\ell}$ and $e^{-H_\ell}$ are uniformly bounded.
For $i\in I_k$ we also have $e^{2\Phi_k}\le C$ on $D_i'$.
This follows from smoothness of $H_k$ if $k\in J$. If $k\in I$,
then $p_k\ne p_i$, so $\Phi_k=H_k$ throughout $D_{p_i}$.
Replacing one factor at a time and taking absolute values gives
\begin{equation}\label{higher-integral-difference}
 |M_k-\widehat M_k|
 \leq C\sum_{i\in I_k}\|d_i\|_1
 \leq C\sum_{i\in I_k}\tau_i^3 .
\end{equation}

We record a sharper bound where the supports overlap.
Even if many indices share one pole, at most two of them are
neighbors of a given $k$. Suppose $I_k=\{i,\ell\}$ with
$p_i=p_\ell=p$. In the common chart, with $r=|x|$, the difference
of the two products is
\[
 d_i e^{-H_\ell}+e^{-H_i}d_\ell+d_i d_\ell .
\]
Both unmodified factors are $O(r^2)$ on $D_p$. Hence
\[
 \int_M |d_i|e^{-H_\ell}\,dv_g
 \leq C\tau_i^2\int_0^{R_i}r^3\,dr\leq C\tau_i^4 ,
\]
and the other single difference satisfies the analogous estimate.
The product is supported in the smaller disk, so
\[
 \int_M |d_i d_\ell|\,dv_g
 \leq C\tau_i^2\tau_\ell^2\min\{\tau_i,\tau_\ell\}
 \leq C(\tau_i^4+\tau_\ell^4).
\]
Since $|h_k|e^{2\Phi_k}$ is bounded on $D_p$, we obtain
\begin{equation}\label{higher-coincident}
 |M_k-\widehat M_k|\le C(\tau_i^4+\tau_\ell^4)
 \qquad (p_i=p_\ell,\ i,\ell\in I_k,\ i\ne\ell).
\end{equation}
This also covers a component $k$ concentrating at a different pole.
After decreasing $c$ we also have $\widehat M_j\geq c$ for $j\in J$.
Since $|I_k|\leq2$, \eqref{higher-integral-difference} gives
$|M_k-\widehat M_k|\le 2C\tau_*^3$. Choose $\tau_*$ so that
$2C\tau_*^3\le c/2$. Then $M_k\ge\widehat M_k/2>0$ for all $k$.
The mean value theorem gives
$|\log M_k-\log\widehat M_k|\le 2|M_k-\widehat M_k|/\widehat M_k$,
and hence
\begin{equation}\label{higher-log-stability}
 |\log M_k-\log\widehat M_k|
 \leq
 \begin{cases}
 C\sum_{i\in I_k}\tau_i^3,& k\in J,\\
 C\tau_k^2\sum_{i\in I_k}\tau_i^3,& k\in I.
 \end{cases}
\end{equation}

\begin{proof}[Proof of Proposition~\ref{higher-independent}]
The energy is
\[
 E(\phi)=\sum_{k=1}^N\int_M|\nabla\Phi_k|^2\,dv_g
          -\sum_{k=1}^{N-1}\int_M\nabla\Phi_k\cdot\nabla\Phi_{k+1}\,dv_g .
\]
For adjacent $i,k\in I$, the corrections
$\zeta_i$ and $\zeta_k$ have disjoint supports for every admissible
choice of scales. Thus the entire change in the mixed energy is
\[
 -\sum_{i\in I}\sum_{k\sim i}
          \int_M\nabla\zeta_i\cdot\nabla H_k\,dv_g .
\]
Here $H_k$ is smooth on $\overline{D_{p_i}}$ for $k\sim i$.
Although $\zeta_i$ need not belong to $H^1$, it belongs to
$W^{1,s}$ for $1<s<2$ and has compact support in $D_{p_i}$.
Integration by parts against $H_k$ is therefore valid. Since
$\bar H_i=0$, we get
\[
 -\int_M\nabla\zeta_i\cdot\nabla H_k\,dv_g
 =\rho_k\bar\Phi_i-
 \begin{cases}
  0,&k\in I,\\
  \rho_k\displaystyle\int_M\zeta_i F_k\,dv_g,&k\in J.
 \end{cases}
\]
If $k\in J$, the factor $e^{-H_i}$ in $F_k$ gives
$|F_k|\le Cr_i^2$ on $D_i'$, where $r_i$ is the coordinate radius
at $p_i$. By \eqref{sc-correction},
\[
 \int_M|\zeta_i F_k|\,dv_g
 \leq C\tau_i^2\int_0^{R_i}r\,dr\leq C\tau_i^3 .
\]
If $k$ has two neighbors with the same pole, $F_k=O(r_i^4)$
there, so the same integral is $O(\tau_i^4)$.
For each $j\in J$ put $\Xi_j=\sum_{i\in I_j}\zeta_i$.
The change in the mixed energy is therefore exactly
\[
 \sum_{i\in I}(\rho_{i-1}+\rho_{i+1})\bar\Phi_i
       -\sum_{j\in J}\rho_j\int_M F_j\Xi_j\,dv_g .
\]
Also, $\bar\phi=A\bar\Phi$ and $\bar\Phi_j=0$ for $j\in J$, so
\[
 \sum_{k=1}^N\rho_k\bar\phi_k
 =\sum_{i\in I}(8\pi-\rho_{i-1}-\rho_{i+1})\bar\Phi_i .
\]
Combining these identities with \eqref{regular-pairing} gives
\begin{align}\label{higher-independent-energy}
 E(\phi)+\sum_{k=1}^N\rho_k\bar\phi_k
 &=\sum_{i\in I}\left(\int_M|\nabla\Phi_i|^2\,dv_g
             +8\pi\bar\Phi_i-2\pi V_i(p_i)\right)\notag\\
 &\quad+\frac12\sum_{j\in J}\rho_j\int_MG_jF_j\,dv_g
       -\sum_{j\in J}\rho_j\int_M F_j\Xi_j\,dv_g .
\end{align}

For $i\in I$ the weight $h_i e^{-V_i}$ extends smoothly across
the poles and is positive near $p_i$. Its integral against
$e^{2\Phi_i}$ is $\widehat M_i$. For $j\in J$ we have
$M_j=\beta_j^{-1}\int_M F_j e^{-\Xi_j}\,dv_g$.
We therefore obtain from \eqref{higher-independent-energy}
\begin{align*}
 J_\rho(\phi)
 &=\sum_{i\in I}\left(\int_M|\nabla\Phi_i|^2\,dv_g
       +8\pi\bar\Phi_i-4\pi\log\widehat M_i-2\pi V_i(p_i)\right)\\
 &\quad+\sum_{j\in J}\rho_j\left(\log\beta_j
                 +\tfrac12\int_M G_jF_j\,dv_g\right)\\
 &\quad-4\pi\sum_{i\in I}\log\frac{M_i}{\widehat M_i}
       -\sum_{j\in J}\rho_j\left(
        \log\int_M F_j e^{-\Xi_j}\,dv_g
        +\int_M F_j\Xi_j\,dv_g\right).
\end{align*}
Only the last line involves interactions between scales. Since
$\log\int_M F_j e^{-\Xi_j}\,dv_g=\log M_j-\log\widehat M_j$
and each $i$ has at most two neighbors,
\eqref{higher-log-stability} and the estimates for $\zeta_i F_j$ give
\[
 \sum_{k=1}^N\rho_k\left|\log\frac{M_k}{\widehat M_k}\right|
 +\sum_{j\in J}\rho_j\int_M |F_j\Xi_j|\,dv_g
 \le C\sum_{i\in I}\tau_i^3 .
\]
This bound uses no sign condition on $F_j$.

For $i\in I$ we subtract $4\pi$ times \eqref{sc-active-log}
from \eqref{sc-self-energy}. The terms in $\log S_i$ cancel. Since $A_i=2B_i-V_i(p_i)$,
the corresponding summand in the first line is
\begin{align*}
 &4\pi\bigl(B_i-1-\log\pi-\log h_i(p_i)-A_i\bigr)-2\pi V_i(p_i)\\
 &\qquad-\bigl(\mathcal D_i(p_i;\rho)+|P_i|^2\bigr)
              \tau_i^2\log\frac1{\tau_i^2}+O(\tau_i^2)\\
 &=-4\pi\bigl(1+\log\pi+\log h_i(p_i)+\tfrac12 A_i\bigr)
       -\bigl(\mathcal D_i(p_i;\rho)+|P_i|^2\bigr)
              \tau_i^2\log\frac1{\tau_i^2}+O(\tau_i^2).
\end{align*}
Summing gives
\begin{equation}\label{ex-common-expansion}
 J_\rho(\phi)=\mathcal B_I-
 \sum_{i\in I}\bigl(\mathcal D_i(p_i;\rho)+|P_i|^2\bigr)
        \tau_i^2\log\frac1{\tau_i^2}
 +O\left(\sum_{i\in I}\tau_i^2\right).
\end{equation}
The separate errors are $O(\tau_i^2)$ and the total error from
the interactions is $O(\sum_{i\in I}\tau_i^3)$, uniformly in all
scale ratios. Since $P_i=0$ by \eqref{sc-location}, this proves
\eqref{higher-independent-expansion}.

By positivity of the $M_k$ we may
subtract $\log\int_Mh_k e^{\phi_k}\,dv_g$ from each $\phi_k$
to obtain a function in $\mathcal H$ with the same value of
$J_\rho$. Thus $m\leq J_\rho(\phi)$. Letting all scales tend to
zero and using \eqref{ex-common-lower}, we get $m=\mathcal B_I$.
Fix
$k\in I$ and take $\tau_k=s$ and $\tau_i=s^2$ for $i\ne k$ in $I$.
Then
\begin{equation}\label{123-independent-scale-strict}
 m\leq J_\rho(\phi)=m-\mathcal D_k(p_k;\rho)s^2\log(1/s^2)+O(s^2).
\end{equation}
The other leading terms are $O(s^4\log(1/s))$. Dividing by
$s^2\log(1/s^2)$ and letting $s\downarrow0$ gives
$\mathcal D_k(p_k;\rho)\leq0$.
\end{proof}

\subsection{Proof of the existence criterion}\label{sec-main-proof}
\begin{proof}[Proof of Theorem~\ref{ex-existence}]
Fix a sequence $\epsilon\downarrow0$. For each $\epsilon$, choose
any minimizer $u^\epsilon$ of $J_{\rho^\epsilon}$ on $\mathcal H$
with parameters given by \eqref{ex-approximation}. The estimates of
Section~\ref{sec-uniform} allow us to pass to a subsequence
satisfying \eqref{higher-sequence}.

Suppose first that $I=\varnothing$. Since every $\beta_i$ is
positive, all the means are bounded. On $\mathcal H$ we have
\[
 E(u^\epsilon)=J_{\rho^\epsilon}(u^\epsilon)
        -\sum_i\rho_i^\epsilon\overline{u_i^\epsilon}\leq C
\]
by \eqref{ex-minimum-convergence}. Positive definiteness of
$A^{-1}$ and Poincar\'e's inequality bound $u^\epsilon$ in
$H^1(M)^N$. The scalar Moser--Trudinger inequality, applied to
$q u_i^\epsilon$, bounds $e^{u_i^\epsilon}$ in every finite
$L^q(M)$ with $q>1$. Elliptic estimates in \eqref{ex-approx-system}
and bootstrapping yield a further subsequence converging in
$C^\infty(M)^N$ to a solution $u$ of \eqref{ex-system}.
In particular $u\in\mathcal H$, and
\eqref{ex-minimum-convergence} gives $J_\rho(u)=m$.
This is alternative~{\rm(i)}.

If $I\ne\varnothing$, every $i\in I$ is critical by
\eqref{ex-mean-alternatives}. We have the measure limits
\eqref{common-atom}, the separation of adjacent poles and the
product estimate \eqref{feas-product}. Proposition~\ref{higher-independent}
gives \eqref{higher-component-sign} at each pole.
This is alternative~{\rm(ii)}, which precludes smooth convergence
because at least one mean tends to $-\infty$.

Finally, assume \eqref{ex-positivity} for some smooth admissible
$v$. In alternative~{\rm(ii)}, any $i\in I$ would satisfy
$p_i\in\mathcal K_i(v)$ and $\mathcal D_i(p_i;\rho)\leq0$,
contradicting \eqref{ex-positivity}. Thus alternative~{\rm(i)}
holds and $J_\rho$ attains its infimum on $\mathcal H$.
\end{proof}

\subsection{Coincident poles and the concentration level in type
\texorpdfstring{$A_3$}{A3}}\label{sec-triples}

Let $N=3$. By \eqref{123-cube-identity} the nonzero local mass
vectors are among
\[
 (1,0,0),\qquad(0,1,0),\qquad(0,0,1),\qquad(1,0,1).
\]
Suppose $1,3\in I$ and $p_1=p_3=p$. By uniqueness of the
mean-zero Green function, $H_1=H_3$ and hence $G_1=G_3$.
The potential $H_2$ is smooth near $p$, so $G_2-4\log r$
is smooth there. In particular, $e^{G_2}$ has a fourth-order
zero, as used in the estimate for the two neighboring factors.

At a common pole the identities \eqref{sc-location} for $k=1,3$
have the same $\psi_k$, $\Lambda_k$ and $V_k=H_2$. Subtracting
them gives
\begin{equation}\label{23-balance}
 p\in M_1^+\cap M_3^+,\qquad \nabla_g\log(h_1/h_3)(p)=0 .
\end{equation}
In particular, if $\nabla_g\log(h_1/h_3)$ does not vanish on
$M_1^+\cap M_3^+$, the poles are distinct.

Still assuming $p_1=p_3=p$, let $I=\{1,3\}$. The equation for the remaining potential reads
\[
 -\Delta_gz=2\rho_2\left(
 \frac{h_2 e^{-H_1-H_3}e^z}{\int_M h_2 e^{-H_1-H_3}e^z\,dv_g}-1
 \right),\qquad z=2H_2,\qquad \bar z=0.
\]
Here $\rho_2$ can equal $4\pi$. Since $A_1=A_3$, the level is
\[
 \mathcal B_{\{1,3\}}=-8\pi(1+\log\pi)-4\pi A_1
 -4\pi\log(h_1(p)h_3(p))+\rho_2\log\beta_2
 +\frac{\rho_2}{2}\int_MG_2 F_2\,dv_g .
\]
By \eqref{higher-coincident}, $\log M_2+\log\beta_2$ is $O(\tau_1^4+\tau_3^4)$.

We next take $\rho=(4\pi,4\pi,4\pi)$.
When all three components concentrate, there is no regular
equation to solve. This allows us to compare concentration levels
at different triples. Fix any triple
$q=(q_1,q_2,q_3)$ with $q_i\in M_i^+$, $q_1\ne q_2$ and
$q_2\ne q_3$. Let
$H_i$ be the mean-zero Green potential with pole $q_i$ and
let $B_i$ denote its constant term as in \eqref{sc-local-data}.
In this case the level depends only on the triple. By symmetry
of the Green function, $H_i(q_j)=H_j(q_i)$ for neighboring
indices. Substituting $A_i=2B_i-V_i(q_i)$ in
\eqref{ex-common-level}, we obtain
\begin{align}\label{123-level}
 \mathcal B(q_1,q_2,q_3)
 &=-12\pi(1+\log\pi)-4\pi\sum_{i=1}^3(\log h_i(q_i)+B_i)
      \notag\\
 &\quad+4\pi\bigl(H_2(q_1)+H_2(q_3)\bigr).
\end{align}
Use \eqref{sc-patch} at the $q_i$ with $J=\varnothing$.
All the estimates leading to \eqref{ex-common-expansion} use only
positivity at the poles, the Green equations and separation of
adjacent poles. In particular, \eqref{higher-coincident} covers
$q_1=q_3$. We evaluate $P_i$ by the expression in
\eqref{sc-location} at $q_i$, without assuming it vanishes.
Letting the three scales tend to zero gives
\begin{equation}\label{123-all-triples-comparison}
 m\leq\mathcal B(q_1,q_2,q_3).
\end{equation}
If $\mathcal D_k(q_k;\rho)+|P_k|^2>0$ for some $k$,
we take $\tau_k=s$ and $\tau_i=s^2$ for $i\ne k$. For small $s$,
\begin{align*}
 m\leq J_\rho(\phi)
 &=\mathcal B(q_1,q_2,q_3)
   -\bigl(\mathcal D_k(q_k;\rho)+|P_k|^2\bigr)s^2\log(1/s^2)+O(s^2)\\
 &<\mathcal B(q_1,q_2,q_3).
\end{align*}

Suppose now that all three means tend to $-\infty$ along our
minimizing sequence, and let $p=(p_1,p_2,p_3)$ be its limiting
triple. By \eqref{ex-common-lower} and \eqref{123-all-triples-comparison},
\[
 \mathcal B(p)\leq m\leq\mathcal B(q)
             \qquad\text{for every such }q .
\]
Taking $q=p$ gives $m=\mathcal B(p)$. Thus $p$ minimizes
\eqref{123-level} among all admissible triples, including those
with coincident endpoints. By \eqref{higher-component-sign},
\[
 \begin{aligned}
 \Delta_g\log h_k(p_k)+4\pi-2K(p_k)&\leq0,\qquad k=1,3,\\
 \Delta_g\log h_2(p_2)-2K(p_2)&\leq0.
 \end{aligned}
\]

\medskip

\noindent\textbf{AI use declaration.}
We used ChatGPT (OpenAI) to assist with literature searches, the formulation and checking of mathematical arguments, 
and the drafting and revision of the manuscript, including parts of the proofs. We take
responsibility for the mathematical results, the accuracy of the references, and the final content
of the manuscript.

\end{document}